\documentclass{article}

\usepackage{geometry}
\usepackage{authblk}
\usepackage{caption}
\usepackage{hyperref}
\usepackage{color}
\usepackage{amssymb}
\usepackage{amsmath}
\usepackage{amsthm}
\usepackage{arydshln}
\usepackage{bbm}
\usepackage{blindtext}
\blindmathtrue
\usepackage{mathrsfs}
\usepackage{enumerate}
\usepackage{graphicx}
\usepackage{subfig}
\usepackage{csquotes}
\numberwithin{equation}{section}
\usepackage{thmtools}

\newcommand{\R}{\mathbb{R}}

\newcommand{\B}{\mathbb{B}}
\renewcommand{\P}{\mathbb{P}}
\newcommand{\E}{\mathbb{E}}

\newcommand{\cA}{\mathcal{A}}
\newcommand{\cB}{\mathcal{B}}

\newcommand{\cF}{\mathcal{F}}

\newcommand{\cL}{\mathcal{L}}

\newcommand{\1}{\mathbbm{1}}

\newtheorem{Theorem}{Theorem}[section]

\newtheorem{Lemma}[Theorem]{Lemma}
\newtheorem{Remark}[Theorem]{Remark}

\begin{document}
\title{Risk-Sensitive Asset Management with an Alpha-CIR Factor Model}
\author[1]{Mariem Abdellatif}
\author[2]{Peng Jin}
\author[3]{Barbara R\"udiger}
\author[4]{Chiraz Trabelsi}
\affil[1]{RWTH Aachen University, Germany\\ \texttt{abdellatif@stochastik.rwth-aachen.de}}
\affil[2]{Guangdong Provincial/Zhuhai Key Laboratory of IRADS, and Department of Mathematical Sciences, Beijing
Normal-Hong Kong Baptist University, Zhuhai 519087, China\\ \texttt{pengjin@bnbu.edu.cn}}
\affil[3]{University of Wuppertal, Germany\\ \texttt{ruediger@uni-wuppertal.de}}
\affil[4]{Université Grenoble Alpes, LJK, ASAR, France\\ \texttt{chiraz.trabelsi@univ-grenoble-alpes.fr}}
\date{} 

\maketitle

\begin{abstract}
In this article, we investigate a risk-sensitive asset management (RSAM) stochastic optimal control problem. 
Specifically, we consider the RSAM problem of finding an optimal investment strategy $h$ for a risk-averse ($\theta>0$) investor over a finite time horizon. This investor is assumed to reside in a financial market driven by an $\alpha$-CIR factor model, an affine process that extends the standard Cox–Ingersoll–Ross (CIR) model by incorporating a jump part driven by $\alpha$-stable Lévy processes with index $\alpha \in (1,2)$. We obtain a semi-explicit representation of the optimal investment strategy maximizing the wealth of the investor and we prove its optimality.
\end{abstract}
\section{Introduction}

Risk-sensitive control was first introduced by Jacobson in 1973 \cite{MR441523} and further developed by Peter Whittle in 1990 \cite{MR1093001}. This belongs to the general framework of stochastic control (see e.g. \cite{MR2179357}) considering the decision maker's degree of risk aversion. The literature on risk-sensitive control theory application in financial decision making is rich. We refer, for instance, to the work of Bielecki, Pliska $\&$ Sheu \cite{MR2193508} (see, also \cite{hata2017risk, MR3625839, MR1675114, MR2756016, MR3038020}).
\\
\\
 Our objective is to investigate a risk-sensitive asset management (RSAM) problem over a finite time horizon in a financial market driven by an $\alpha$-CIR factor model. In this context, we consider an investor whose wealth process $X^h=(X_t^{h_{\cdot}})_{t\ge 0}$ is governed by the stochastic differential equation (SDE)
\begin{equation*}
 \frac{d X_{t}^{h_{\cdot}}}{X_{t}^{h_{\cdot}}}= (1-h_{t}) \frac{dS_{t}^{0}}{S_{t}^{0}}+h_{t} \frac{dS_{t}^{1}}{S_{t}^{1}}, \; X_0^{h_{\cdot}}=x,
\end{equation*}
where $x>0$ is the initial wealth of the investor, $h=(h_t)_{t\ge 0}$ is a control process describing the investment strategy. Here, $S^0$ and $S^1$ are the prices of two assets governed by the system of SDEs
\begin{align*} 
\begin{cases}
  \frac{dS_{t}^{0}}{S_{t}^{0}}&=r(Y_{t}) dt, \; S^{0}_{0}=1, \\
   \frac{dS_{t}^{1}}{S_{t}^{1}}&=\mu(Y_{t})dt+ \lambda \sqrt{Y_{t}} dW_{t}, \; S_{0}^{1} \geq 0,
\end{cases}
\end{align*}
 where $r$ and $\mu$ are two affine functions. The process and $Y=(Y_t)_{t\ge 0}$ in the system above is called the factor model and is given as the solution of the following SDE
 \begin{equation}\label{factor_model}
    dY_{t}=a(b-Y_{t}) dt+\sigma \sqrt{Y_{t}} dB_{t}+\sigma_{Z}  \int_{0}^{\infty}  Y_{t-}^{1/\alpha} z \Tilde{N}(dt,dz), \; Y_0\ge 0.
\end{equation}
where $B=(B_t)_{t\ge 0}$ is a standard Brownian motion and $N(dt,dz)$ is a Poisson random measure on $(0,\infty)^2$ with intensity $dt \nu(dz)$, while $\nu(dz)$ is the corresponding Lévy measure given by 
\begin{displaymath}
     \nu(dz)=C_{\alpha} z^{-(1+\alpha)} \1_{\{z>0\}} dz, \; \alpha \in (1,2),
\end{displaymath}
for $C_\alpha>0$, an $\alpha$-dependent constant. The Brownian motion and the compensated Poisson random measure are assumed to be independent of each other.
\\
\\
We let $T \in (0,\infty)$ and $\theta \in (0,\infty)$ and consider the following risk-sensitized optimal asset management problem: maximize the criterion
 \begin{displaymath}
 \; E_T^{h_{\cdot}}:= -\frac{1}{\theta} \log \E \left [  \exp\left(-\theta \log X_T^{h_{\cdot}}\right)\right ].
    \end{displaymath}
Here, the parameter $\theta>0$ represents the investor's degree of risk aversion.
A Taylor expansion of $E_T^{h_{\cdot}}$ around $\theta=0$ evidences the vital role played by the risk sensitivity parameter $\theta$
\begin{equation*}
     E_{T}^{h_{\cdot}}=\E[\log X_{T}^{h_{\cdot}}]-\frac{\theta}{2} \mathrm{Var}[ \log X_{T}^{h_{\cdot}}]+O(\theta^{2}).
\end{equation*}
This expansion shows that maximizing $E_T^{h_{\cdot}}$ can be interpreted as maximizing $\E[\log X_{T}^{h_{\cdot}}]$ subject to a penalty for variance.
In other words, this optimization problem can be interpreted as finding an optimal investment strategy $h$ that maximizes the wealth $X^h$ of the investor and minimizing the risk.

Our risk-sensitive stochastic optimal control problem is inspired by the earlier work H. Hata $\&$ J. Sekine \cite{hata2017risk} and also Bielecki, Pliska $\&$ Sheu \cite{MR2193508}.

Notice that by taking $\sigma_{Z}=0$ in \eqref{factor_model}, the factor model $Y$ is reduced to the CIR factor model. In this case, a risk-sensitive stochastic control problem on an infinite horizon  has been investigated by Bielecki, Pliska $\&$ Sheu \cite{MR2193508}.

In \cite{hata2017risk}, the authors considered a factor model to be the Wishart autoregressive (WAR) jump-diffusion process, which is a positive-definite matrix-valued process. In $1$-dimension, the WAR process with jumps reduces to the CIR process with jumps, where the Lévy measure $\nu(dz)$ characterizing the (intensity) of the jumps, has finite first moment. The Lévy measure characterizing our factor model is assumed not to have a finite first moment for the small jumps. In other words, $\int_0^1 z \nu(dz)=\infty$. This makes the problem substantially more challenging, especially in proving a verification theorem.
\\
\\
We approach our RSAM problem by employing a change of measure (via a Girsanov theorem), we show that our RSAM problem reduces to solving a certain stochastic control problem. This control problem can then be approached by employing dynamic programming and solving the associated HJB equation. We provide a formal derivation of the HJB equation for our problem. Then, we show the existence of a solution to the HJB equation. In particular, we show that there exists a solution of a certain semi-explicit form. Finally, we prove a verification theorem by showing that the obtained solution to the HJB equation solves the original RSAM problem.

\section{Market model with Alpha-CIR Factor}\label{Market_model-with_Alpha-CIR_Factor}
In this section, we formulate an optimal dynamic asset management problem with a risk-sensitive optimality criterion. Let $(\Omega, \cF, (\cF_{t})_{t\geq 0}, \P)$ be a filtered probability space that satisfies the usual conditions. Let $B:=(B_{t})_{t \ge 0}$ and $\beta:=(\beta_{t})_{t \ge 0}$ be two one-dimensional $(\cF_{t})_{t\geq 0}$-Brownian motions independent of each other, and $Z=(Z_{t})_{t\geq 0}$ be a spectrally positive $\alpha$-stable $\alpha\in (1,2)$ Lévy process independent of $(B,\beta)$ with corresponding Lévy measure given by 
\begin{equation}\label{Levy_measure}
    \nu(dz)=C_{\alpha} z^{-(1+\alpha)} \1_{\{z>0\}} dz, \; \alpha \in (1,2),
\end{equation}
where $C_{\alpha}:=(\Gamma(-\alpha))^{-1}$. 

Next, using the two-dimensional $\cF_{t}$-Brownian motion $(B, \beta)$ and a constant $\rho \in (-1,1)$, we define another one-dimensional Brownian motion $W:=(W_{t})_{t \ge 0}$ by 
\begin{displaymath}
    W_{t}:= \rho B_{t} +\sqrt{1-|\rho|^{2}} \beta_{t},
\end{displaymath}
which is correlated with $B$ as $d\left< W,B \right>_{t}=\rho dt$, where $\left< \cdot, \cdot \right>$ denotes the quadratic covariation.
\\
Let us now consider a financial market comprising, for instance, a customary bank account and a stock. The securities market also involves a single factor that serves as a model for interest rates. The price process of the asset $S^{0}:=(S_{t}^{0})_{t\geq 0}$ and the price process of the asset $S^{1}:=(S_{t}^{1})_{t\geq 0}$ are governed by the system of stochastic differential equations (SDEs)
\begin{equation*}
    \frac{dS_{t}^{0}}{S_{t}^{0}}=r(Y_{t}) dt, \; S^{0}_{0}=1
\end{equation*}
\begin{equation*}
    \frac{dS_{t}^{1}}{S_{t}^{1}}=\mu(Y_{t}) dt+ \lambda \sqrt{Y_{t}} dW_{t}, \; S_{0}^{1} \geq 0
\end{equation*}
\begin{equation}\label{dynamic of the factor process}
    dY_{t}=a(b-Y_{t}) dt +\sigma \sqrt{Y_{t}} dB_{t}+\sigma_{Z} Y_{t-}^{1/\alpha} dZ_{t}, \; Y_{0} \geq 0 \; \text{a.s.}
\end{equation}
with $a, b, \lambda, \sigma, \sigma_{Z}>0, \alpha \in (1,2)$, where, for $y\ge 0$, 
\begin{displaymath}
    r(y):=r_{0}+r_{1}y, \;  r_{0} \in \R , r_{1}\ge 0
\end{displaymath}
\begin{displaymath}
    \mu(y):=r(y)+\lambda^{2}y \delta, 
\end{displaymath}
Let $N(ds,dz)$ be a Poisson random measure on $(0,\infty)^{2}$ with intensity measure given by $ds \nu(dz)$, with $\nu(dz)$ given by \eqref{Levy_measure}. Then, the Lévy-Itô representation of $Z$ takes the form  
\begin{equation}\label{Lévy-Itô representation of Z}
    Z_{t}=\gamma t+\int_{0}^{t} \int_{\{ z \le 1\}} z \Tilde{N}(ds, dz) +\int_{0}^{t} \int_{\{ z > 1\}} z N(ds, dz), \; t\geq 0, \; Z_0=0
\end{equation}
where 
\begin{displaymath}
    \gamma:=-\E\left [ \int_{0}^{1} \int_{\{ z >1\}} z N(ds, dz) \right ]
\end{displaymath}
and $\Tilde{N}(ds,dz):= N(ds,dz)-ds \nu(dz)$ is the compensated Poisson random measure on $(0,\infty)^{2}$ that corresponds to $N(ds,dz)$. Since $\int_{|z|\ge 1} z \nu(dz)=C_{\alpha} \int_{|z|\ge 1} z^{-\alpha} dz <\infty, \alpha \in (1,2)$, then the process $Z_t$ can be represented as 
\begin{displaymath}
    Z_t=\int_0^t \int_{\R_+} z \tilde{N}(ds,dz).
\end{displaymath}
and the dynamics of the factor process $Y$ in \eqref{dynamic of the factor process}, combined with \eqref{Lévy-Itô representation of Z}, can then be rewritten as follows: 

\begin{equation}\label{factor_dynamics_when_Z_is_an_alpha_stable_compensated_Levy_process}
     dY_{t}=a(b-Y_{t}) dt+\sigma \sqrt{Y_{t}} dB_{t}+\sigma_{Z}  \int_{0}^{\infty} z Y_{t^{-}}^{1/\alpha} \Tilde{N}(dt,dz), \; Y_0=y \ge 0. 
 \end{equation}
The existence and uniqueness of a non-negative solution to \eqref{factor_dynamics_when_Z_is_an_alpha_stable_compensated_Levy_process} follows from Fu and Li [\cite{MR2584896}, Theorem 5.3]. We call the solution $Y=(Y_{t})_{t\geq 0}$ that satisfies \eqref{dynamic of the factor process} the $\alpha$-CIR process with parameters $(a,b,\sigma,\sigma_{Z},\alpha)$ and denote it by $\alpha\text{-CIR}(a,b,\sigma,\sigma_{Z},\alpha)$. Moreover, $Y$ is a CBI process with branching mechanism $R$ given by 
    \begin{equation}\label{explicit_expression_R}
        R(u)=au+\frac{1}{2} \sigma^2 u^2+\sigma_Z^{\alpha} u^{\alpha},
    \end{equation}
    and immigration rate 
    \begin{equation*}
        F(u)=abu.
    \end{equation*} 
 \begin{Remark}
 Note that for $\alpha \in (1,2)$, the factor process $Y$ does not have a second moment for big jumps and does not have a first moment for small jumps. In other words, we have 
 \begin{displaymath}
     \int_0^1 z \nu(dz)=\infty, \; \text{and} \; \int_1^{\infty} z^2\nu(dz)=\infty.
 \end{displaymath} 
\end{Remark}

\section{Risk-Sensitive Asset Management (RSAM)}
Consider a self-financing investor in response to an investment strategy $h=(h_{t})_{t\geq 0}$ whose wealth process $X^{h_{\cdot}}:=(X^{h_{\cdot}}_{t})_{t\geq 0}$ is governed by the SDE 
\begin{equation}\label{Wealth process}
    \frac{d X_{t}^{h_{\cdot}}}{X_{t}^{h_{\cdot}}}= (1-h_{t}) \frac{dS_{t}^{0}}{S_{t}^{0}}+h_{t} \frac{dS_{t}^{1}}{S_{t}^{1}},
\end{equation}
with initial endowment $X_{0}^{h_{\cdot}}=x>0$. Let $T \in (0,\infty)$ and $\theta \in (0,\infty)$ be given, and define the risk-sensitized expected value of the log of the portfolio value in response to an investment strategy $h_{\cdot}$ by 
\begin{equation}\label{criterion_under_P}
    E_{T}^{h_{\cdot}}:= -\frac{1}{\theta} \log \E \left [  \exp\left(-\theta \log X_T^{h_{\cdot}}\right)\right ]= -\frac{1}{\theta} \log \E \left [ (X_T^{h_{\cdot}})^{-\theta}\right ],
\end{equation}
where $\E(\cdot)$ is the expectation with respect to $\P$.
\\
\\
\textbf{RSAM problem with finite horizon:} We are interested in finding an optimal control $\hat{h}$ that maximizes the criterion $E_T^{h_{\cdot}}$. Let us set the value function
\begin{equation}\label{RSAM}
    \Gamma_{T}(\theta):= \sup_{h_{\cdot} \in \cA_{T}} -\frac{1}{\theta} \log \E \left [ (X_T^{h_{\cdot}})^{-\theta}\right ],
\end{equation}
where $\cA_{T}$ is a set of all admissible investment strategies $h_{\cdot}$ over the investment period $[0, T]$ (to be defined later in Section \ref{Verification_theorem}).
\subsection{Formal Derivation of the HJB Equation}
Let
\begin{displaymath}
    \cL_{2}:=\left\{ (f_{t})_{t\ge 0}: \text{progressively measurable and} \int_{0}^{T} f_{t}^{2} Y_{t} dt <\infty \; \text{a.s. for all} \; 0<T<\infty \right\},
\end{displaymath} 
\\
The dynamics of the wealth process \eqref{Wealth process}, together with the dynamics of the two assets $S^0$ and $S^1$ \eqref{dynamic of the factor process} can be rewritten as 
\begin{align*}
    \frac{dX_{t}^{h_{\cdot}}}{X_{t}^{h_{\cdot}}}&=(1-h_{t})r(Y_{t}) dt+h_{t}\left ( \mu(Y_{t}) dt+ \lambda \sqrt{Y_{t}} dW_{t}\right )
    \\
    &=\left[ r(Y_{t})+h_{t} \lambda^{2} Y_{t} \delta \right] dt+ \lambda h_{t} \sqrt{Y_{t}} dW_{t}.
\end{align*}
By Itô's formula, the log of the portfolio value in response to a strategy $h_{\cdot}$ is 
\begin{align*}
    \log X_{t}^{h_{\cdot}}&= \log X_0+\int_{0}^{t}  \left[ r(Y_{u})+h_{u} \lambda^{2} Y_{t} \delta \right] du-\frac{1}{2} \lambda^{2} \int_{0}^{t} Y_{u} h_{u}^{2} du+\lambda \int_{0}^{t} h_{u} \sqrt{Y_{u}} dW_{u}
    \\
    &= \int_{0}^{t} \left[r(Y_{u})+h_{u} \lambda^{2} Y_{t} \delta-\frac{1}{2} \lambda^{2} Y_{u} h_{u}^{2} \right] ds +\lambda \int_{0}^{t} h_{u} \sqrt{Y_{u}} dW_{u}.
\end{align*}
It follows that
\begin{displaymath}
    X_{t}^{h_{\cdot}}=x\exp\left\{ \int_{0}^{t} \left[r(Y_{u})+h_{u} \lambda^{2} Y_{t} \delta-\frac{1}{2} \lambda^{2} Y_{u} h_{u}^{2} \right] du +\lambda \int_{0}^{t} h_{u} \sqrt{Y_{u}} dW_{u} \right\}
\end{displaymath}
and 
 \begin{align}
 \begin{split}
 (X_{t}^{h_{\cdot}})^{-\theta} \notag &=x^{-\theta}\exp\left\{ -\theta\int_{0}^{t}\left[r(Y_{u})+h_{u} \lambda^{2} Y_{t} \delta-\frac{1}{2} \lambda^{2} Y_{u} h_{u}^{2} \right] du -\theta \lambda \int_{0}^{t} h_{u} \sqrt{Y_{u}} dW_{u} \right\}
 \\
 \notag &=x^{-\theta}\exp\left\{ -\theta\int_{0}^{t}\left[r(Y_{s})+h_{s} \lambda^{2} y_{s} \delta-\frac{1}{2} \lambda^{2} Y_{s} h_{s}^{2} \right] ds -\theta \lambda \int_{0}^{t} h_{s} \sqrt{Y_{s}} dW_{s} \right.
    \\
    &\quad\left. +\frac{\theta^{2}}{2} \lambda^{2} \int_{0}^{t} h_{s}^{2} Y_{s} ds- \frac{\theta^{2}}{2} \lambda^{2} \int_{0}^{t} h_{s}^{2} Y_{s} ds \right\}
     \\
    \notag &= x^{-\theta} \exp\left\{ -\theta\int_{0}^{t}\left[r(Y_{u})+h_{u} \lambda^{2} Y_{u} \delta-\frac{1}{2} \lambda^{2} h_{u}^{2} Y_{u} -\frac{\theta}{2} \lambda^{2} h_{u}^{2} Y_{u} \right] du \right.
        \\
        & \quad\left. -\theta \lambda \int_{0}^{t} h_{u} \sqrt{Y_{u}} dW_{u} - \frac{\theta^{2}}{2} \lambda^{2} \int_{0}^{t} h_{u}^{2} Y_{u} du\right\}.
\end{split}
\end{align}
We finally find that 
\begin{equation} \label{expression_of_X}
    (X_{T}^{h_{\cdot}})^{-\theta}= x^{-\theta}\exp\left\{- \theta \int_{0}^{T} l(Y_{u},h_{u}) du\right\} M_{T}^{(\theta h_{\cdot})},
\end{equation}
where
\begin{equation}\label{def_function_l}
    l(y,h):=r(y)+h\lambda^{2}\delta y-\frac{1}{2} (1+\theta)\lambda^{2} h^{2} y,
\end{equation}
and 
\begin{equation}\label{M_is_a_martingale}
    M_{t}^{(\theta h_{\cdot})}:=\exp\left\{-\theta \lambda \int_{0}^{t} h_{u} \sqrt{Y_{u}} dW_{u} - \frac{1}{2} \theta^{2}\lambda^{2} \int_{0}^{t} h_{u}^{2} Y_{u} du \right\}.
\end{equation}
\begin{Lemma}
 Let $h_{\cdot} \in  \cL_{2}$ and assume, as in \cite{MR2057928} Theorem 5.2.3, p.212-213, that
   \begin{displaymath}
       \E\left[\int_0^T   (M_{u}^{(\theta h_{\cdot})})^2 h_u^2 Y_u du \right]< \infty,
   \end{displaymath}
   then the process $(M_t^{(\theta h_{\cdot})})_{t \in [0,T]}$ in \eqref{M_is_a_martingale} is a martingale. In particular, $\E[ M_{t}^{(\theta h_{\cdot})}]=\E[ M_{0}^{(\theta h_{\cdot})}]=1$.
\end{Lemma} 
\begin{proof}
   Define
    \begin{displaymath}
        \Theta_t :=- \int_0^t \theta \lambda h_u \sqrt{Y_u} dW_u -\frac{1}{2} \int_0^t \theta^2 \lambda^2  h_u^2 Y_u du.
    \end{displaymath}
    and $f(x)=e^x$ so that $f^{\prime}(x)=e^x$ and $f^{\prime \prime}(x)=e^x$, we have by Itô's formula
    \begin{align*}
        d M_{t}^{(\theta h_{\cdot})} &= df(\Theta_t)
        \\
        &= f^{\prime}(\Theta_t) d\Theta_t +\frac{1}{2} f^{\prime \prime}(\Theta_t)d \left\langle  \Theta, \Theta \right\rangle_t
        \\
        &= e^{\Theta_t} (- \theta \lambda h_t \sqrt{Y_t} dW_t -\frac{1}{2} \theta^2 \lambda^2  h_t^2 Y_t dt) + \frac{1}{2} e^{\Theta_t} \theta^2 \lambda^2 h_t^2 Y_t dt 
        \\
        &= -\theta \lambda  M_{t}^{(\theta h_{\cdot})} h_t \sqrt{Y_t} dW_t.
        \end{align*}
        Integrating both sides of the previous equation, we see that 
        \begin{equation}\label{M_is_a_martingale_under_P}
             M_{t}^{(\theta h_{\cdot})} =  M_{0}^{(\theta h_{\cdot})}-\int_0^t \theta \lambda  M_{u}^{(\theta h_{\cdot})} h_u \sqrt{Y_u} dW_u, \;  M_{0}^{(\theta h_{\cdot})}=1.
        \end{equation}
Hence, because Itô integrals are martingales \cite[Theorem 4.3.1, p.134]{MR2057928}, $ M_{t}^{(\theta h_{\cdot})}$ is a martingale.  
\end{proof}


Let
\begin{equation}\label{def_of_A1}
    \cA^1:=\left\{ h_{\cdot} \in \cL_{2} : M^{\theta h_{\cdot}}=(M_{t}^{ (\theta h_{\cdot})})_{t \ge 0} \; \text{is a martingale} \right\},
\end{equation}
The next step will involve a change of measure. 
\\
\\
\textbf{Change of measure:} For $h_{\cdot}\in \cA^{1}$, we define the probability measure $\tilde{\P}$ on $(\Omega, \cF_T)$ via the Radon-Nikodym derivative 
\begin{displaymath}
   \frac{d\tilde{\P}}{d\P} \bigg|_{\cF_{t}}:= M_{t}^{(\theta h_{\cdot})}, \; t\in [0,T],
\end{displaymath}
and we let $\tilde{\E}[\cdot]$ denote the expectation with respect to the probability measure $\tilde{\P}$. From \eqref{expression_of_X}, we see that the criterion $E_T^{h_{\cdot}}$ in \eqref{criterion_under_P} is given by
\begin{equation*}
  E_T^{h_{\cdot}}=\log x-\frac{1}{\theta} \log \left( \tilde{\E} \left[\exp\left(-\theta \int_{0}^{T} l(Y_{u},h_{u}) du\right) \right] \right).
\end{equation*}
and, consequently, \eqref{RSAM} becomes
\begin{equation}\label{value_fct_RSAM}
    \Gamma_T(\theta)=\log x+\sup_{h_{\cdot} \in \cA_T}\left\{  -\frac{1}{\theta} \log \left( \tilde{\E} \left[\exp\left(-\theta \int_{0}^{T} l(Y_{u},h_{u}) du\right) \right] \right)  \right\}.
\end{equation}

According to the Girsanov-Meyer theorem \cite[Theorem 39, p.134]{MR2273672} the process $\tilde{B}=(\tilde{B}_{t})_{t \ge 0}$ defined by  
\begin{displaymath}
    \Tilde{B}_t=B_t+\theta \lambda \rho \int_0^t h_u \sqrt{Y_u} du 
\end{displaymath}
is a standard Brownian motion under $\tilde{\P}$. Moreover, fix $A \in \cB(\R_{+})$, then $N([0,t]\times A)$ is a $\tilde{\P}$-Poisson process with intensity $\nu(A) dt$.

Consequently, under $\tilde{\P}$, the dynamics of the factor process $Y$ are given by 
\begin{align}\label{dynamics of Y under the new probability measure}
   dY_{t} 
   &=f(Y_{t},h_{t}) dt+\sigma \sqrt{Y_{t}} d\tilde{B}_t+\sigma_{Z} \int_{0}^{\infty} z Y_{t-}^{1/\alpha}\Tilde{N}(dt,dz),
\end{align}
where we define
\begin{equation}\label{def_function_f}
    f(y,h):=ab- (a+\theta \sigma \lambda \rho h)y.
\end{equation}
In summary, we have shown that the RSAM problem \eqref{RSAM} is equivalent to the stochastic control problem of maximizing the criterion
\begin{equation}\label{SCP}
     -\frac{1}{\theta} \log \tilde{\E} \left[\exp\left\{ -\theta \int_{0}^{T} l(Y_{u},h_{u}) du\right\} \right].
\end{equation}
over the set of all admissible controls $\cA_{T}$ for a controlled process $Y_{t}$ satisfying \eqref{dynamics of Y under the new probability measure}. In the remainder of the section, we formally derive the HJB equation associated with the RSAM \eqref{SCP}.
Let $0\le t\le T<\infty$, and consider the value function
\begin{equation*}
    V(t,y)=\sup_{h_{\cdot} \in \cA_{t,T}^1} -\frac{1}{\theta} \log \tilde{\E}_{t,y} \left[ \exp \left\{-\theta \int_t^T l(Y_s,h_s) ds  \right\} \right],
\end{equation*}
where we denote by $\tilde{\E}_{t,y}[\cdot]$ the expectation under the probability measure $\tilde{\P}$ with initial condition $(t,y)$, and
\begin{equation*}
    \cA_{t,T}^1 :=\left\{ h_{\cdot} \1_{[t,T]}: h_{\cdot} \in \cA^1 \right\}.
\end{equation*}
Then, the HJB equation associated with $V(t,y)$ is given by
\begin{align}\label{HJB_eq}
    -\partial_t V \notag&= \frac{1}{2} \sigma^2 y \partial_y^2 V-\frac{\theta}{2} \sigma^2 y \left( \partial_y V \right)^2 
    +\sup_{h \in \R} \left\{
    f(y,h) \partial_y V+l(y,h) \right\}
    \\
    &+y \sigma_Z^{\alpha} \int_{0}^{\infty} \left\{ -\frac{1}{\theta} \left ( e^{-\theta \left [V(t,y+\tilde{z})-V(t,\tilde{z}) \right ] }-1\right )- \tilde{z} \partial_y V \right\}  \nu(d\tilde{z}), \; V(T,y)=0,
\end{align}
where the functions $l$ and $f$ are given by \eqref{def_function_l} and \eqref{def_function_f}, respectively, and $\nu(d\tilde{z})$ is given by \eqref{Levy_measure}.
It is convenient to transform the HJB equation \eqref{HJB_eq} into a simpler form. A straightforward calculation shows that the maximizing value of $h$ must satisfy
\begin{displaymath}
    -\theta \sigma \lambda \rho y \frac{\partial }{\partial y} V(t,y)+\lambda^2 \delta y-(1+\theta) \lambda^2 h y=0.
\end{displaymath}
In other words, the maximizer for the HJB equation \eqref{HJB_eq} is given by 
\begin{equation}\label{maximizer_of_the_HJB_equation}
    h^{\ast}(t,y)=\frac{1}{1+\theta} \left( \delta-\frac{\theta \sigma \rho}{\lambda} \frac{\partial}{\partial y} V (t,y) \right).
\end{equation}
and it is in fact our candidate for the optimal investement strategy.
Setting $h^{\ast}(t,y)$ in \eqref{HJB_eq}, we obtain the following lemma.
\begin{Lemma}\label{equivalent_HJB_eq}
    The HJB equation \eqref{HJB_eq} can be rewritten as 
    \begin{align}\label{HJB_eq_2}
    - \partial_t V(t,y) \notag &= y \frac{1}{2} \sigma^{2}  \partial_y^2 V(t,y) -y \left(\partial_y V(t,y)\right)^{2} H
    \\
    \notag & \hspace{2em}+  \partial_y V(t,y) \left ( ab- Ky \right )+ A y+r_0
    \\
    & \hspace{2em}+ y \sigma_Z^{\alpha} \int_{0}^{\infty} \left\{ -\frac{1}{\theta} \left ( e^{-\theta \left [ V(t,y+\tilde{z})-V(t,y) \right ] }-1\right )- \tilde{z} \partial_y V(t,y) \right\} \nu(d\tilde{z}),
\end{align}
where we define 
\begin{align*}
    &H:=  \frac{\theta \sigma^2}{2} \left(1- \frac{\theta \rho^2}{1+\theta} \right) \; (>0),
    \\
    &K:=a+\frac{\theta}{1+\theta} \lambda \sigma \delta \rho,
    \\
    &A:=r_1+\frac{1}{2} \frac{1}{1+\theta} \lambda^2 \delta^2 \; \; (\ge 0),
\end{align*} 
where, $\theta, a,\sigma, \lambda >0, r_1\ge 0, \delta \in \R$.
\end{Lemma}
\section{Existence of a classical \texorpdfstring{$C^{1,2}$}{C1,2} solution} \label{sec_4} 
In this section, we discuss the first main result of this chapter. We show that the HJB equation \eqref{HJB_eq} or equivalently \eqref{HJB_eq_2} has a classical $C^{1,2}$ solution. 
With the help of Lemma \ref{equivalent_HJB_eq}, it is straightforward to see the following:
\begin{Theorem}[Solution of the HJB equation] \label{Solution_HJB}
The HJB equation \eqref{HJB_eq_2} has a solution of the form
    \begin{equation}\label{Solution_HJB_eq}
         \hat{V}(t,y)=P(t)y+G(t), \; t \in [0,T],
    \end{equation}
 where $P: [0,T] \to \R_{+}$, and $G:[0,T] \to \R$ solve the following system of ordinary differential equations (ODEs):
    \begin{align}\label{system_of_ODEs}
       \notag & \frac{d}{dt} P(t)=H (P(t))^2+K P(t)-A+ \sigma_Z^{\alpha} \int_0^{\infty} \left\{\frac{1}{\theta} \left (e^{-\theta P(t) \tilde{z}}-1\right )+\tilde{z} P(t) \right\} \nu(d\tilde{z}), \; P(T)=0
        \\
        & \frac{d}{dt}G(t)=-abP(t)-r_0, \; G(T)=0.
    \end{align}
\end{Theorem}
\begin{proof}
 The proof follows from a straightforward computation.
\end{proof}

\begin{Remark}
    Note that the system of ODEs \eqref{system_of_ODEs} is formulated with terminal conditions. Such a system can be equivalently rewritten as an initial value problem by performing a change of variables in time. Specifically, let $\tilde{P}(t)=P(T-t)$ and $\tilde{G}(t)=G(T-t)$, for all $0\le t\le T$. Then, the system of ODEs \eqref{system_of_ODEs} becomes
  \begin{align}\label{second_system_of_ODEs}
        & \frac{d}{dt} \tilde{P}(t)=-H (\tilde{P}(t))^2-K \tilde{P}(t)+A-\sigma_Z^{\alpha} \int_0^{\infty} \left\{\frac{1}{\theta} \left (e^{-\theta \tilde{P}(t) \xi}-1\right )+\tilde{z} \tilde{P}(t) \right\} \nu(d\tilde{z}), \; \tilde{P}(0)=0
        \\
       \notag & \frac{d}{dt}  \tilde{G}(t)=ab \tilde{P}(t)+r_0, \; \tilde{G}(0)=0.
 \end{align}
 Moreover, the integral term in \eqref{system_of_ODEs} can be simplified as follows 
    \begin{align*}
         I &:= \int_0^{\infty} \left\{\frac{1}{\theta} \left (e^{-\theta \tilde{P}(t) \tilde{z}}-1\right )+\tilde{z} \tilde{P}(t) \right\} \nu(d\tilde{z})
         \\
         &=\int_0^{\infty} \left\{\frac{1}{\theta} \left (  e^{-\theta \tilde{P}(t) \tilde{z}}-1\right )+ \tilde{z} \tilde{P}(t) \right\} C_{\alpha} \tilde{z}^{-(1+\alpha)} d\tilde{z}=\theta^{\alpha-1} (\tilde{P}(t))^{\alpha}, \; \alpha \in (1,2).
    \end{align*}
Consequently, the system of ODEs \eqref{system_of_ODEs} can be finally rewritten as 
 \begin{align}
       \notag & \frac{d}{dt} \tilde{P}(t)=-H (\tilde{P}(t))^2-K \tilde{P}(t)+A-K_{\alpha} (\tilde{P}(t))^{\alpha}, \; \tilde{P}(0)=0
        \\
       & \frac{d}{dt}  \tilde{G}(t)=ab \tilde{P}(t)+r_0, \; \tilde{G}(0)=0,
 \end{align}
 where $K_{\alpha}=\sigma_Z^{\alpha} \theta^{\alpha-1} \;  (>0)$.
\end{Remark}

\begin{Lemma}\label{solutions_of_ODEs}
    For each $t\ge 0, \alpha \in (1,2)$, there exists a unique solution to the system of ODEs
    \begin{align}\label{ODE_1}
     \notag   & \frac{d}{dt} \tilde{P}(t)=-H (\tilde{P}(t))^2-K \tilde{P}(t)+A-K_{\alpha} (\tilde{P}(t))^{\alpha}, \; \tilde{P}(0)=0
       \\
     & \frac{d}{dt}  \tilde{G}(t)=ab \tilde{P}(t)+r_0, \; \tilde{G}(0)=0.
    \end{align}
\end{Lemma}

\begin{proof}
It is enough to show the existence of a unique nonnegative solution $\tilde{P}(t)$ to the system of ODEs \eqref{ODE_1}.
Define the function 
\[
F(u)=\begin{cases}
-Hu^{2}-Ku+A-K_{\alpha}u^{\alpha}, & u\ge0.\\
-Hu^{2}-Ku+A-K_{\alpha}(-u)^{\alpha}, & u<0.
\end{cases}
\]
Then $F$ is $C^{1}$ on $(-\infty,\infty)$, then locally Lipschitz
on $\mathbb{R}$. By the Picard–Lindelöf theorem \cite{MR69338}, there exists $t_1>0$ such that the ODE 
\begin{equation}
\frac{d}{dt}\tilde{P}(t)=F\left(\tilde{P}(t)\right),\;\tilde{P}(0)=0\label{eq: ode F}
\end{equation}
has a unique solution $\tilde{P}(t)$ on $[0,t_1)$. The maximal lifetime of the solution is 
\begin{displaymath}
    T^{\ast}:=\liminf_{n \to \infty} \left\{t: \tilde{P}(t) \ge n  \right\} \le \infty.
\end{displaymath}
We show that $T^{\ast}=\infty$. To this end, we derive an upper bound for $\tilde{P}(t), \; t \le T^{\ast}$. Indeed, we have 
\begin{displaymath}
    \frac{d}{dt} \tilde{P}(t)\le -K \tilde{P}(t)+A.
\end{displaymath}
Applying Gronwall lemma yields
\begin{align*}
    \tilde{P}(t) &\le e^{-K t} \tilde{P}(0)+\int_0^t A e^{-Kt+Ks} ds
    \\
    &=A e^{-Kt} \int_0^t e^{Ks} ds
    \\
    &=\frac{A}{K} \left( 1-e^{-Kt}\right), \; \forall t \in [0,t_1).
\end{align*}
By the continuation theorem \cite{MR69338}, Theorem 4.1 p. 15, the solution of \eqref{ODE_1} cannot explode. Consequently, $T^{\ast}=\infty$.
Next, we show that the solution $\tilde{P}(t)$ is non-negative. Define the function 
\[
f(u)=\begin{cases}
-Hu^{2}-Ku-K_{\alpha}u^{\alpha}, & u\ge0.\\
-Hu^{2}-Ku-K_{\alpha}(-u)^{\alpha}, & u<0.
\end{cases}
\]
We have 
\[
\frac{d}{dt}\tilde{P}(t)\ge-H(\tilde{P}(t))^{2}-K\tilde{P}(t)-K_{\alpha}(\tilde{P}(t))^{\alpha}=f\left(\tilde{P}(t)\right),\;\tilde{P}(0)=0.
\]
Consider the ODE
\begin{equation}\label{ODE_2}
    \frac{d}{dt} \tilde{g}(t)=f(\tilde{g}(t)), \; \tilde{g}(0)=0.
\end{equation}
Since $f(0)=0$, the constant function $\tilde{g}(t)\equiv 0$ is an obvious solution of the ODE \eqref{ODE_2}. Moreover, since $f$ is locally Lipschitz on $\R$, then by the comparison theorem (see, e.g., \cite{MR972977}), $\tilde{P}(t) \ge \tilde{g}(t)=0$, for all $t\ge 0$. This concludes the proof. 
\qedhere
\end{proof}

\subsection{Verification theorem}\label{Verification_theorem}
Let 
\begin{displaymath}
   \cA_T:=\left\{ h_{\cdot}:=(h_t)_{t\in [0,T]}; \; \text{bounded}, \; \cF_t \text{-progressively measurable} \right\},
\end{displaymath}
be the space of all admissible investment strategies. 

\begin{Remark}
    Note that $\cA_T \subseteq \cL_2$ as a consequence of the conservative property of the factor process $Y$ and the boundedness of the control process $h$.
\end{Remark}

\begin{Theorem}[Verification argument and optimal investment strategy]\label{verification_theorem}
The investment strategy $\hat{h}:=(\hat{h}_t)_{t \in [0,T]} \in \cA_T$, defined by
      \begin{displaymath}
         \hat{h}_{t}:=\frac{1}{1+\theta} \left( \delta-\frac{\theta \sigma \rho}{\lambda}  P(t) \right), 
      \end{displaymath}
is an optimal investment strategy for the RSAM problem \eqref{RSAM}, where $P(t)$ solves the ODE \eqref{system_of_ODEs}. Moreover,
\begin{equation}\label{Verf_value_function}
     \Gamma_{T}(\theta)=\log x+ \hat{V}(0,Y_0)
\end{equation}
holds, where $\hat{V}$ is the solution of the HJB equation \eqref{HJB_eq_2} given by \eqref{Solution_HJB_eq}.
\end{Theorem}

\begin{proof}
 We show that the solution $\hat{V}$ of the HJB equation \eqref{HJB_eq} constructs the value function of the RSAM problem \eqref{RSAM} and that the candidate strategy $\hat{h}$ is indeed an optimal investment strategy. To do this, we take $h_{\cdot} \in \cA_{T-t}$ and define
 \begin{align}\label{verfication_process}
 \Phi_{s}^{(\theta h_{\cdot})}&:=M_{s}^{(\theta h_{\cdot})} \exp\left[ -\theta \left\{ \hat{V}(t+s,Y_s)+\int_0^s l(Y_u,h_u) du \right\}  \right ], \; s\in [0,T-t]
\end{align}
 where $l$ is given by \eqref{def_function_l} and the processes $Y$ and $M^{(\theta h_{\cdot})}$ are given by \eqref{factor_dynamics_when_Z_is_an_alpha_stable_compensated_Levy_process} and \eqref{M_is_a_martingale}, respectively.
  Write $\Phi_{s}^{(\theta h_{\cdot})}=M_s^{(\theta h_{\cdot})} G_s^{(\theta h_{\cdot})}$, where the process $G_s^{(\theta h_{\cdot})}=(G^{(\theta h_{\cdot})})_{s \in [0,T-t]}$ is defined as  
 \begin{displaymath}
     G_s^{(\theta h_{\cdot})}=\exp \left\{-\theta \left( \hat{V}(t+s, Y_s)+\int_0^s l(Y_u,h_u) du \right) \right\} :=e^{-\theta L_s},
 \end{displaymath}
with
 \begin{displaymath}
     L_s:= \hat{V}(t+s, Y_s)+\int_0^s l(Y_u,h_u) du,
 \end{displaymath}
By Itô's formula, we have 
\begin{align*}
    dL_s&=  \left[\frac{\partial}{\partial s} \hat{V}(t+s,Y_{s})+ \frac{\partial}{\partial y} \hat{V}(t+s,Y_{s}) a(b-Y_s)\right.
    \\
    &\quad\left.
    + \frac{1}{2} \frac{\partial^2}{\partial y^2} \hat{V}(t+s,Y_s)  \sigma^2 Y_s +l(Y_s,h_s)\right] ds
    \\
    &+ \frac{\partial}{\partial y} \hat{V}(t+s,Y_{s}) \sigma \sqrt{Y_s} dB_s
    \\
    &+\int_0^{\infty} \left( \hat{V}(t+s,Y_{s-}+z\sigma_Z Y_{s-}^{1/\alpha})-\hat{V}(t+s,Y_{s-}) \right) \tilde{N}(ds,dz)
    \\
    &+\int_0^{\infty} \left\{ \hat{V}(t+s,Y_{s}+z\sigma_Z Y_{s}^{1/\alpha})-\hat{V}(t+s,Y_{s}) -z\sigma_Z Y_{s}^{1/\alpha} \frac{\partial}{\partial y} \hat{V}(t+s,Y_{s})  \right\} \nu(dz) ds. 
\end{align*}
Reapplying Itô's formula for the process $G_s=e^{-\theta L_s}$, we obtain
\begin{align*}
    dG_s&=-\theta G_s \frac{\partial}{\partial y} \hat{V}(t+s,Y_{s}) \sigma \sqrt{Y_s} dB_s
    \\
    &-\theta G_s \left[\frac{\partial}{\partial s} \hat{V}(t+s,Y_{s})+ \frac{\partial}{\partial y} \hat{V}(t+s,Y_{s}) a(b-Y_s)+ \frac{1}{2} \frac{\partial^2}{\partial y^2} \hat{V}(t+s,Y_s)  \sigma^2 Y_s +l(Y_s,h_s)\right] ds
    \\
    &+\frac{1}{2}\theta^2 G_s \left(\frac{\partial}{\partial y} \hat{V}(t+s,Y_{s}) \right)^2 \sigma^2 Y_s ds
    \\
    &+ G_{s-} \int_0^{\infty} \left(e^{-\theta \left( \hat{V}(t+s,Y_{s-}+z\sigma_Z Y_{s-}^{1/\alpha})-\hat{V}(t+s,Y_{s-}) \right)} -1\right) \tilde{N}(ds,dz)
    \\
    &+G_{s} \left\{\int_0^{\infty} \left(e^{-\theta \left(\hat{V}(t+s,Y_{s}+z\sigma_Z Y_{s}^{1/\alpha})-\hat{V}(t+s,Y_{s}) \right)}-1\right)+\theta z\sigma_Z Y_{s}^{1/\alpha} \frac{\partial}{\partial y} \hat{V}(t+s,Y_{s}) \right\}\nu(dz) ds
\end{align*}
Now, by Itô's product formula we obtain
    \begin{align*}
    d\Phi_{s}^{(\theta h_{\cdot})}&= M_{s}^{(\theta h_{\cdot})} dG_s^{(\theta h_{\cdot})} + G_{s-}^{(\theta h_{\cdot})} dM_s^{(\theta h_{\cdot})}+ d {\left [ G^{(\theta h_{\cdot})}, M^{(\theta h_{\cdot})} \right ]_s}.
    \end{align*}

Consequently,
\begin{align*}
    d \Phi_s&= M_{s}^{(\theta h_{\cdot})} G_{s-}^{(\theta h_{\cdot})} \left[ -\theta \frac{\partial}{\partial y} \hat{V}(t+s,Y_{s}) \sigma \sqrt{Y_s} dB_s \right.
    \\
    &\quad\left.- \theta \left[\frac{\partial}{\partial s} \hat{V}(t+s,Y_{s})+ \frac{\partial}{\partial y} \hat{V}(t+s,Y_{s}) a(b-Y_s)+ \frac{1}{2} \frac{\partial^2}{\partial y^2} \hat{V}(t+s,Y_s)  \sigma^2 Y_s +l(Y_s,h_s)\right] ds \right.
    \\
    &\quad\left.+\frac{1}{2}\theta^2 \left(\frac{\partial}{\partial y} \hat{V}(t+s,Y_{s}) \right)^2 \sigma^2 Y_s ds\right.
    \\
    &\quad\left.+  \int_0^{\infty} \left(e^{-\theta \left( \hat{V}(t+s,Y_{s-}+z\sigma_Z Y_{s-}^{1/\alpha})-\hat{V}(t+s,Y_{s-}) \right)} -1\right) \tilde{N}(ds,dz)\right.
    \\
    &\quad\left.+ \left\{\int_0^{\infty} \left(e^{-\theta \left(\hat{V}(t+s,Y_{s}+z\sigma_Z Y_{s}^{1/\alpha})-\hat{V}(t+s,Y_{s}) \right)}-1\right)+\theta z\sigma_Z Y_{s}^{1/\alpha} \frac{\partial}{\partial y} \hat{V}(t+s,Y_{s}) \right\}\nu(dz) ds
    \right]
    \\
    &+ M_{s}^{(\theta h_{\cdot})} G_{s-}^{(\theta h_{\cdot})} \left[ -\theta \lambda h_s \sqrt{Y_s} (\rho dB_s + \sqrt{1-|\rho|^2} d\beta_s)  \right]
    \\
    &+ M_{s}^{(\theta h_{\cdot})} G_{s-}^{(\theta h_{\cdot})} \left[ \theta^2 \sigma \lambda h_s Y_s \rho \frac{\partial}{\partial y} \hat{V}(t+s,Y_{s}) ds \right],
\end{align*}
and
\begin{equation}\label{ito_formula_for_phi}
    \frac{d \Phi_{s}^{(\theta h_{\cdot})}}{\Phi_{s-}^{(\theta h_{\cdot})}}= \frac{d \xi_{s}^{(\theta h_{\cdot})}}{\xi_{s-}^{(\theta h_{\cdot})}}-\theta (\cL_s^{(\theta h_{\cdot})} \hat{V})(t+s,Y_s) ds,
\end{equation}
where we define the process $\xi^{(\theta h_{\cdot})}:=(\xi_s^{(\theta h_{\cdot})})_{s \in [0,T-t]}$ by 
\begin{align}\label{def_of_xi}
     \frac{d \xi_{s}^{(\theta h_{\cdot})}}{\xi_{s-}^{(\theta h_{\cdot})}} \notag &=-\theta \sqrt{Y_s}  \left( \lambda h_s \rho+\sigma \frac{\partial}{\partial y} \hat{V}(t+s,Y_s) \right) dB_s-\theta \lambda \rho h_s \sqrt{Y_s} \sqrt{1-|\rho|^2} d\beta_s
     \\
     &+\int_0^{\infty} \left( e^{-\theta \left[\hat{V}(t+s,Y_{s-}+z\sigma_Z Y_{s-}^{1/\alpha})-\hat{V}(t+s,Y_{s-}) \right]} -1\right) \tilde{N}(ds,dz), \; \xi_0^{( \theta h_{\cdot})}=1,
\end{align}
and write 
\begin{align*}
     (\cL_s^{(\theta h_{\cdot})} \hat{V})(t+s,y)&= \frac{\partial}{\partial s} \hat{V}(t+s,y)+ f(y,h) \frac{\partial}{\partial y} \hat{V}(t+s,y)+l(y,h)
    \\
    &+\frac{1}{2} \sigma^2 y \frac{\partial^2}{\partial y^2} \hat{V}(t+s,y)-\frac{1}{2} \theta (\frac{\partial}{\partial y} \hat{V}(t+s,y))^2 \sigma^2 y 
    \\
    &+\int_0^{\infty} \left\{ -\frac{1}{\theta}\left( e^{-\theta \left[ \hat{V}(t+s,y+z\sigma_Z y^{1/ \alpha})-\hat{V}(t+s,y)\right]}-1\right)-z\sigma_Z y^{1/\alpha} \frac{\partial}{\partial y} \hat{V}(t+s,y)   \right\} \nu(dz).
\end{align*}

 \begin{align*}
\frac{dG_s^{(\theta h_{\cdot}})}{G_{s-}^{(\theta h_{\cdot})}}&=-\theta \frac{\partial}{\partial y} \hat{V}(t+s,Y_{s}) \sigma \sqrt{Y_s} dB_s
    \\
    &- \theta \left[\frac{\partial}{\partial s} \hat{V}(t+s,Y_{s})+ \frac{\partial}{\partial y} \hat{V}(t+s,Y_{s}) a(b-Y_s)+ \frac{1}{2} \frac{\partial^2}{\partial y^2} \hat{V}(t+s,Y_s)  \sigma^2 Y_s +l(Y_s,h_s)\right] ds
    \\
    &+\frac{1}{2}\theta^2 \left(\frac{\partial}{\partial y} \hat{V}(t+s,Y_{s}) \right)^2 \sigma^2 Y_s ds
    \\
    &+  \int_0^{\infty} \left(e^{-\theta \left( \hat{V}(t+s,Y_{s-}+z\sigma_Z Y_{s-}^{1/\alpha})-\hat{V}(t+s,Y_{s-}) \right)} -1\right) \tilde{N}(ds,dz)
    \\
    &+ \left\{\int_0^{\infty} \left(e^{-\theta \left(\hat{V}(t+s,Y_{s}+z\sigma_Z Y_{s}^{1/\alpha})-\hat{V}(t+s,Y_{s}) \right)}-1\right)+\theta z\sigma_Z Y_{s}^{1/\alpha} \frac{\partial}{\partial y} \hat{V}(t+s,Y_{s}) \right\}\nu(dz) ds.
    \end{align*}
Performing a change of variables for the last integral term $\tilde{z}=z\sigma_Z y^{1/\alpha}$, we obtain 
\begin{align*}
     (\cL_s^{(\theta h_{\cdot})} \hat{V})(t+s,y)&= \frac{\partial}{\partial s} \hat{V}(t+s,y)+ f(y,h) \frac{\partial}{\partial y} \hat{V}(t+s,y)+l(y,h)
    \\
    &+\frac{1}{2} \sigma^2 y \frac{\partial^2}{\partial y^2} \hat{V}(t+s,y)-\frac{1}{2} \theta (\frac{\partial}{\partial y} \hat{V}(t+s,y))^2 \sigma^2 y 
    \\
    &+y \sigma_Z^{\alpha} \int_0^{\infty} \left\{ -\frac{1}{\theta}\left( e^{-\theta \left[ \hat{V}(t+s,\tilde{z})-\hat{V}(t+s,y)\right]}-1\right)-\tilde{z} \frac{\partial}{\partial y} \hat{V}(t+s,y)   \right\} \nu(d\tilde{z}).
\end{align*}
Next, combining the previous equations \eqref{verfication_process}--\eqref{def_of_xi}, applying Itô's formula to the process $(\log \Phi_u^{(\theta h_{\cdot})})_{u\in [0,T-t]}$ and integrating from $0$ to $s$, we obtain
\begin{align*}
    \log \Phi_s^{(\theta h_{\cdot})}&=\log \Phi_0^{(\theta h_{\cdot})}+\int_0^s  -\theta \sqrt{Y_u} \left( \lambda h_s \rho+\sigma \frac{\partial}{\partial y} \hat{V}(t+u,Y_u) \right) dB_u 
    \\
    &-\theta \lambda \rho h_u \sqrt{Y_u} \sqrt{1-|\rho|^2} d\beta_u- \theta \int_0^s (\cL_u^{(\theta h_{\cdot})} \hat{V})(t+u,Y_u) du
    \\
    &-\frac{1}{2} \int_0^s \left[ \left(-\theta \sqrt{Y_u} \left( \lambda h_u \rho+\sigma \frac{\partial}{\partial y} \hat{V}(t+u,Y_u) \right) \right)^2+ \left( -\theta \lambda \rho h_u \sqrt{Y_u} \sqrt{1-|\rho|^2}\right)^2 \right] du
    \\
    &+ \int_0^s \int_0^{\infty} -\theta \left[\hat{V}(t+u,Y_{u}+z\sigma_Z Y_{u}^{1/\alpha})-\hat{V}(t+u,Y_{u}) \right] \tilde{N}(du,dz)
    \\
    &+\int_0^s \int_0^{\infty} \left( e^{-\theta \left[\hat{V}(t+u,Y_{u}+z\sigma_Z Y_{u}^{1/\alpha})-\hat{V}(t+u,Y_{u}) \right]} -1\right) \nu(dz) du
    \\
    &=\log \Phi_0^{(\theta h_{\cdot})}+ \int_0^s F(u,Y_u) dB_u-\frac{1}{2} \int_0^s F^2(u,Y_u) du
    + \int_0^s g(u,Y_u) d\beta_u
    \\
    &-\frac{1}{2} \int_0^s g^2(u,Y_u) du+ \int_0^s\int_0^1  \eta(u,Y_{u-},z \sigma_Z Y_{u-}^{1/ \alpha}) \tilde{N}(du,dz)
   \\
   &+ \int_0^s \int_0^1 \left\{ \eta(u,Y_{u},z \sigma_Z Y_{u}^{1/ \alpha})- (e^{\eta(u,Y_{u},z \sigma_Z Y_{u}^{1/ \alpha})}-1) \right\} \nu(dz) du 
  \\
   &+\int_0^s \int_1^{\infty}  \eta(u,Y_{u-},z \sigma_Z Y_{u-}^{1/ \alpha}) N(du,dz)- \int_0^s \int_1^{\infty} (e^{\eta(u,Y_{u},z \sigma_Z Y_{u}^{1/ \alpha})}-1) \nu(dz) du
   \\
    &- \theta \int_0^s (\cL_u^{(\theta h_{\cdot})} \hat{V})(t+u,Y_u) du
    \\
    &=\log \Phi_0^{(\theta h_{\cdot})}+\log (\xi_{s}^{(\theta h_{\cdot})}) - \theta \int_0^s (\cL_u^{(\theta h_{\cdot})} \hat{V})(t+u,Y_u) du.
\end{align*}
Consequently, using \eqref{verfication_process} yields
\begin{equation}\label{formulation_of_verfication_process}
    \Phi_s^{(\theta h_{\cdot})}=\xi_{s}^{(\theta h_{\cdot})} \exp \left\{-\theta \left( \hat{V}(t,y)+ \int_0^s (\cL_u^{(\theta h_{\cdot})} \hat{V})(t+u,Y_u) du \right) \right\}.
\end{equation}
Note that $(\xi_s^{(\theta h_{\cdot})})_{s\in [0,T-t]}$ is a martingale for any $h_{\cdot} \in \cA_{T-t}$ (the proof of this fact is postponed to Lemma \ref{xi_Martingale}). Also, recall that $(\mathcal{L}_s^{(\theta h_{\cdot})} \hat{V})(t+s,Y_s)\leq 0$ a.e., $(s,\omega) \in [0,T-t] \times \Omega$ \; as $\hat{V}$ solves the HJB equation \eqref{HJB_eq} so that 
\begin{align*}
    \Phi_{T-t}^{(\theta h_{\cdot})}&=\xi_{T-t}^{(\theta h_{\cdot})} \exp\left\{ -\theta \left\{ \hat{V}(t,y)+\int_0^{T-t} (\mathcal{L}_u^{(\theta h_{\cdot})}\hat{V})(t+u,Y_u) du \right\} \right\}
    \\
    &\ge \xi_{T-t}^{(\theta h_{\cdot})} \exp\left\{ -\theta \left\{ \hat{V}(t,y)+\int_0^s (\mathcal{L}_u^{(\theta h_{\cdot})} \hat{V})(t+u,Y_u) du \right\} \right\}.
\end{align*}
Next, we check that, for each $h_{\cdot} \in \cA_{T-t}, \; (\Phi_{s}^{(\theta h_{\cdot})})_{s \in [0,T-t]}$ is a submartingale under the probability measure $\P$. Indeed, 
\begin{align*}
    \E \left[ \Phi_{T-t}^{(\theta h_{\cdot})} | \cF_s \right] 
    & \ge \E [\xi_{T-t}^{(\theta h_{\cdot})} \big| \cF_s]  \exp \left\{ -\theta \left( \hat{V}(t,y)+\int_0^{s} (\mathcal{L}_u^{(\theta h_{\cdot})} \hat{V})(t+u,Y_u) du \right)\right\} 
    \\
    &= \xi_s^{(\theta h_{\cdot})} \exp \left\{-\theta \left( \hat{V}(t,y)+ \int_0^{s} (\mathcal{L}_u^{(\theta h_{\cdot})} \hat{V})(t+u,Y_u) du \right)\right\}=\Phi_{s}^{(\theta h_{\cdot})}.
\end{align*}
Taking expectation in \eqref{verfication_process}, then since $\hat{V}(T,y)=0$, we can see that 
\begin{align*}
   \exp\{-\theta \hat{V}(t,y)\} \le \E\left[ \Phi_{T-t}^{(\theta h_{\cdot})} \right]&=\Tilde{\E} \left[\exp \left ( -\theta \int_0^{T-t} l(Y_u,h_u) du  \right) \right]
\end{align*}
 where $\Tilde{\E}(\cdot)$ is the expectation under $\Tilde{\P}$. Thus, we have, for any $h_{\cdot} \in \cA_{T-t}$,
   \begin{equation}\label{Ineq_1}
    -\frac{1}{\theta} \log \Tilde{\E} \left[\exp \left \{-\theta \int_0^{T-t} l(Y_u,h_u) du  \right\} \right] \le \hat{V}(t,y).
\end{equation}
Furthermore, if we define  $\Tilde{h}_{\cdot}:=(\Tilde{h}_s)_{s \in [0,T-t]} \in \cA_{T-t}$ by 
\begin{displaymath}
    \Tilde{h}_s:= h^{\ast}(t+s,Y_s),
\end{displaymath}
where $h^{\ast}(t,y)$ is obtained as the maximizer of the HJB equation \eqref{HJB_eq} and is given by \eqref{maximizer_of_the_HJB_equation}. Then we deduce that $(\mathcal{L}^{(\theta \Tilde{h}_{\cdot})} \hat{V})(t+s,Y_s)=0$ a.e., $(s,\omega) \in [0,T-t] \times \Omega$ as $\hat{V}$ solves the HJB equation \eqref{HJB_eq} and $(\Phi_{s}^{(\theta \Tilde{h}_{\cdot})})_{s \in [0,T-t]}$ is a martingale for $\Tilde{h}_{\cdot} \in \cA_{T-t}$. Indeed, from \eqref{formulation_of_verfication_process} 
\begin{align*}
    \E[\Phi_{T-t}^{(\theta \Tilde{h}_{\cdot})} \big| \cF_s ]&= \E \left[ \xi_{T-t}^{(\theta \Tilde{h}_{\cdot})} \exp \{-\theta \hat{V}(t,y)\} \biggm| \cF_s \right]
    \\
    &= \exp \{-\theta \hat{V}(t,y)\} \E [ \xi_{T-t}^{(\theta \Tilde{h}_{\cdot})} \big| \cF_s ]
    \\
    &= \Phi_{s}^{(\theta \Tilde{h}_{\cdot})}.
\end{align*}
Taking the expectation in \eqref{verfication_process}, we obtain 
\begin{displaymath}
 \exp \{-\theta \hat{V}(t,y)\}=\E[\Phi_{T-t}^{(\theta \Tilde{h}_{\cdot})}]= \Tilde{\E} \left[\exp \left \{-\theta \int_0^{T-t} l(Y_u,\tilde{h}_u) du  \right\} \right],
\end{displaymath}
which means
\begin{equation}\label{Ineq_2}
    \hat{V}(t,y)= -\frac{1}{\theta} \log \Tilde{\E}\left[\exp \left \{-\theta \int_0^{T-t} l(Y_u,\tilde{h}_u) du  \right\} \right].
\end{equation}
Combining \eqref{Ineq_1} and \eqref{Ineq_2}, we deduce that
\begin{equation}\label{V_hat}
    \hat{V}(t,y)= \sup_{h_{\cdot} \in \cA_{T-t}}  -\frac{1}{\theta} \log \Tilde{\E} \left[\exp \left \{-\theta \int_0^{T-t} l(Y_u,h_u) du  \right\} \right].
\end{equation}
Now, let us show that the candidate investment strategy 
\begin{displaymath}
          \hat{h}_{t}:=\frac{1}{1+\theta} \left( \delta-\frac{\theta \sigma \rho}{\lambda}  P(t) \right), \; t \in [0,T]
       \end{displaymath}
is an optimal investment strategy. Note that if we set $V=\hat{V}$ in the expression of $h^{\ast}(t,y)$ given in \eqref{maximizer_of_the_HJB_equation}, $\frac{\partial}{\partial y} \hat{V}(t,y)=P(t)$ is $y$-independent and we have
\begin{align*}
    h^{\ast}(t,y)&=\frac{1}{1+\theta} \left( \delta -\frac{\theta \sigma \rho}{\lambda} \frac{\partial}{\partial y} \hat{V}(t,y)\right)
    \\
    &=\frac{1}{1+\theta} \left(\delta -\frac{\theta \sigma \rho}{\lambda} P(t)\right)=\hat{h}_t.
\end{align*}
Consequently, we have 
\begin{displaymath}
    \tilde{h}_s=h^{\ast}(t+s,Y_s)=\hat{h}_{t+s}, \; \forall s\in [0,T-t].
\end{displaymath}
Now, letting $t=0$ in \eqref{Ineq_2} and \eqref{V_hat}, we obtain
     \begin{align*}
         \hat{V}(0,Y_0)&=\sup_{h_{\cdot} \in \cA_{T}} -\frac{1}{\theta} \log \tilde{\E} \left [ \exp \left\{-\theta \int_0^{T} l(Y_u,h_u) du \right\}  \right ]
         \\
         &=-\frac{1}{\theta} \log \tilde{\E} \left [ \exp \left\{ -\theta \int_0^{T} l(Y_u,\hat{h}_u) du \right\}  \right ].
      \end{align*}
Consequently, by \eqref{value_fct_RSAM}, we obtain
\begin{displaymath}
    \Gamma_T^{\theta}=\log x+\hat{V}(0,Y_0).
\end{displaymath}
and this completes the proof.
\end{proof}

\begin{Lemma}\label{xi_Martingale}
Let $F,g: \R_{+} \times \R \times \Omega \longrightarrow \R$ be two functions such that, for each $t\ge 0$, $(s,y,\omega) \longrightarrow F,g(s,y,\omega)$ are $\cB([0,t]) \times \B(\R) \times \cF_t / \cB(\R)$-measurable. Assume that
\begin{align}\label{condition_on_F_g}
    \notag &  |F^2(s,y,\omega)| \leq k_0 |y|,
    \\
    & |g^2(s,y,\omega)| \leq k_1 |y|,
\end{align}
for some positive constants $k_0, k_1$. Then, the process $\xi^{(\theta h_{\cdot})}=(\xi_s^{(\theta h_{\cdot})})_{s \in [0,T]}$ satisfying \eqref{def_of_xi} is given by 
\begin{align*}
    \xi_{s}^{(\theta h_{\cdot})} &=\exp \left\{ \int_0^s F(u,Y_u) dB_u-\frac{1}{2} \int_0^s F^2(u,Y_u) du \right\}
     \\
    &\times \exp \left\{ \int_0^s g(u,Y_u) d\beta_u-\frac{1}{2} \int_0^s g^2(u,Y_u) du \right\}
   \\
   &\times \exp \left\{ \int_0^s\int_0^1 \eta(u,Y_{u-},z \sigma_Z Y_{u-}^{1/ \alpha}) \tilde{N}(du,dz) \right.
     \\
    &\quad\left. + \int_0^s \int_0^1 \left\{  \eta(u,Y_{u},z \sigma_Z Y_{u}^{1/ \alpha})- (e^{\eta(u,Y_{u},z \sigma_Z Y_{u}^{1/ \alpha})}-1) \right\} \nu(dz) du \right\}
  \\
   &\times \exp \left\{ \int_0^s \int_1^{\infty}  \eta(u,Y_{u-},z \sigma_Z Y_{u-}^{1/ \alpha}) N(du,dz)- \int_0^s \int_1^{\infty} (e^{\eta(u,Y_{u},z \sigma_Z Y_{u}^{1/ \alpha})}-1) \nu(dz) du\right\},
\end{align*}
where
\begin{align*}
     &F(u,Y_u):=-\theta \sqrt{Y_u} \left( \lambda h_u \rho+\sigma \frac{\partial}{\partial y} \hat{V}(t+u,Y_u) \right),
     \\
     &g(u,Y_u):=-\theta \lambda \rho h_u \sqrt{Y_u} \sqrt{1-|\rho|^2},  \; \text{and}\;
     \\
     & \eta(u,Y_{u},z \sigma_Z Y_{u}^{1/ \alpha}):= -\theta \left[\hat{V}(t+u,Y_{u}+z\sigma_Z Y_{u}^{1/\alpha})-\hat{V}(t+u,Y_{u}) \right]
\end{align*}
Moreover, $\xi^{(\theta h_{\cdot})}$ is a martingale.
\end{Lemma}
\begin{proof}
 Consider Equation \eqref{def_of_xi}, then applying Itô's formula to the process $(\log(\xi_u^{(\theta h_{\cdot})}))_{u \ge 0}$ and integrating from $0$ to $s$, we obtain

\begin{align}\label{local_martingale}
    \xi_{s}^{(\theta h_{\cdot})} \notag &=\exp \left\{ \int_0^s F(u,Y_u) dB_u-\frac{1}{2} \int_0^s F^2(u,Y_u) du \right\}
     \\
   \notag &\times \exp \left\{ \int_0^s g(u,Y_u) d\beta_u-\frac{1}{2} \int_0^s g^2(u,Y_u) du \right\}
   \\
   \notag &\times \exp \left\{ \int_0^s\int_0^1  \eta(u,Y_{u-},z \sigma_Z Y_{u-}^{1/ \alpha}) \tilde{N}(du,dz) \right\}
     \\
    \notag &\times \exp \left\{ \int_0^s \int_0^1 \left\{  \eta(u,Y_{u},z \sigma_Z Y_{u}^{1/ \alpha})- (e^{\eta(u,Y_{u},z \sigma_Z Y_{u}^{1/ \alpha})}-1) \right\} \nu(dz) du \right\}
  \\
   &\times \exp \left\{ \int_0^s \int_1^{\infty}  \eta(u,Y_{u-},z \sigma_Z Y_{u-}^{1/ \alpha}) N(du,dz)- \int_0^s \int_1^{\infty} (e^{\eta(u,Y_{u},z \sigma_Z Y_{u}^{1/ \alpha})}-1) \nu(dz) du\right\}.
\end{align}
Now, by \cite{MR2512800} Corollary 5.2.2, p. 288, $\xi^{(\theta h_{\cdot})}$ is a local martingale. We want to show that this is, in fact, a martingale. By \cite{MR2512800} Theorem 5.2.4, p. 289, the process $\xi^{(\theta h_{\cdot})}$ is a martingale if and only if 
\begin{equation}\label{martingale_property}
     \E(\xi_{s}^{(\theta h_{\cdot})})=1 \; \; \text{for all} \; s\ge 0.
 \end{equation}
 We now proceed to show that this condition is satisfied in several steps:
 \\
  First, we define the function $\phi(y):=|y|$, then 
 by Itô's formula we have, for $\phi(y) \ne 0$
    \begin{align*}
        d \phi(Y_s)&= \cL \phi(Y_s) dt+ \sigma \sqrt{Y_s} \frac{\partial }{\partial y} \phi(Y_s) dB_s
        \\
        &+\int_0^{\infty} \left[ \phi(Y_{s-}+\sigma_Z z Y_{s-}^{1/\alpha})-\phi(Y_{s-})  \right] \tilde{N}(ds,dz),
    \end{align*}
    where $\cL$ is the differential operator given by
    \begin{align*}
        \cA \phi(y)&= a(b-y) \phi^{\prime}(y)+\frac{\sigma^2}{2} y \phi^{\prime \prime}(y)+\int_0^{\infty} \left[ \phi(y+\sigma_Z z y^{1/\alpha})-\phi(y)-\sigma_Z z y^{1/\alpha}  \phi^{\prime}(y) \right] \nu(dz).
    \end{align*}
By performing a change of variables $\tilde{z}:= \sigma_Z z y^{1/\alpha}$
    \begin{align}\label{bound_of_the_generator}
        \cA \phi(y)\notag&= a(b-y) \phi^{\prime}(y)+\frac{\sigma^2}{2} \phi^{\prime \prime}(y)
        \\
        \notag &+ \sigma_Z^{\alpha} y \int_0^{\infty} \left[ \phi(y+\tilde{z})-\phi(y)-\tilde{z} \phi^{\prime}(y) \right] \nu(d\tilde{z})
        \\
        &\le ab -ay \le ab+a|y|=ab+a\phi(y).
    \end{align}
    From these, by taking expectation and using Fubini's theorem, we can see that
\begin{align*}
    \E[\phi(Y_s)]&\le \phi(Y_0)+\int_0^s (ab+a \E\left[ \phi(Y_u))\right] du+ \E\left[ \int_0^s \sigma \sqrt{Y_u} \frac{\partial }{\partial y} \phi(Y_u) dB_u \right]
    \\
    &+ \E\left[  \int_0^s \int_0^{1} \left[ \phi(Y_{u-}+\sigma_Z z Y_{u-}^{1/\alpha})-\phi(Y_{u-})  \right] \tilde{N}(du,dz) \right]
    \\
    &+ \E\left[ \int_0^s \int_1^{\infty} \left[ \phi(Y_{u-}+\sigma_Z z Y_{u-}^{1/\alpha})-\phi(Y_{u-})  \right] N(du,dz) \right]
    \\
    &- \E\left[\int_0^s \int_1^{\infty} \left[ \phi(Y_{u-}+\sigma_Z z Y_{u-}^{1/\alpha})-\phi(Y_{u-})  \right] \nu(dz) du \right]
    \\
    &=\phi(Y_0)+ab s+a \int_0^s \E\left[ \phi(Y_u))\right] du.
\end{align*}
We can now apply Gronwall’s inequality to obtain
\begin{displaymath}
     \E[\phi(Y_s)] \le \phi(Y_0) e^{as}+b(e^{as}-1) <\infty, \; s \in [0,T].
\end{displaymath}
 Next, we check that 
     \begin{equation}\label{integrability_cond}
        \xi_s^{(\theta h_{\cdot})} \phi(Y_s)  \in L^{1}(\P), \; \; \text{for all} \; s\in [0,T].
   \end{equation}
This follows from the relation, 
\begin{equation}\label{integrability_cond_to_show}
     \E \left[ \frac{\xi_s^{(\theta h_{\cdot})} \phi(Y_s)}{1+\epsilon \xi_s^{(\theta h_{\cdot})} \phi(Y_s)}  \right] \le e^{c_2 t} \left(\frac{\phi(Y_0)}{1+\epsilon \phi(Y_0)}+\frac{ab}{c_2} \left(1-e^{-c_2 t}\right) \right),
\end{equation}
for some constant $c_2$ independent of $\epsilon$, and where $\epsilon>0$ is arbitrary. Then, taking $\epsilon \downarrow 0$, and using Fatou's lemma, \eqref{integrability_cond} is deduced.
To see \eqref{integrability_cond_to_show}, we use \eqref{bound_of_the_generator} and 
\begin{displaymath}
    d\xi_s^{(\theta h_{\cdot})}= \xi_{s-}^{(\theta h_{\cdot})} \left\{ F(s,Y_s) dB_s+ g(s,Y_s) d\beta_s + \int_0^{\infty} \left( e^{\eta(s, Y_{s-},z \sigma_Z Y_{s-}^{1/\alpha})}-1 \right) \tilde{N}(ds,dz) \right\}, 
\end{displaymath}
where 
\begin{equation}\label{explicit_expression_of_h}
    \eta(s,Y_{s},z \sigma_Z Y_{s}^{1/ \alpha})=-\theta P(t+s) z\sigma_Z Y_{s}^{1/\alpha}.
\end{equation}
From these, by using Itô's formula, we obtain
\begin{align*}
     d(\xi_s^{(\theta h_{\cdot})} \phi(Y_s))&=\xi_{s-}^{(\theta h_{\cdot})} \left\{\cA \phi(Y_s)+ \sigma F(s,Y_s) \sqrt{Y_s} \frac{\partial }{\partial y} \phi(Y_s) \right.
        \\
       &\quad\left.+\int_0^{\infty} \left( \phi(Y_{s-}+\sigma_Z z Y_{s-}^{1/\alpha})-\phi(Y_{s-})  \right) \left( e^{\eta(s, Y_{s-},z \sigma_Z Y_{s-}^{1/\alpha})}-1 \right) \nu(dz)\right\} ds
       \\
       &+\xi_{s-}^{(\theta h_{\cdot})} \left\{ \phi(Y_s) F(s,Y_s) dB_s +\sigma \sqrt{Y_s} \frac{\partial }{\partial y} \phi(Y_s) dB_s+ \phi(Y_s) g(s,Y_s) d\beta_s \right\}
       \\
       &+ \xi_{s-}^{(\theta h_{\cdot})} \int_0^{\infty} \left\{ \phi(Y_{s-}+\sigma_Z z Y_{s-}^{1/\alpha})  e^{\eta(s,Y_{s-},z \sigma_Z Y_{s-}^{1/\alpha})}-\phi(Y_{s-})  \right\}  \tilde{N}(ds,dz).
\end{align*}
Again applying Itô's formula to the process $ \left(\frac{\xi_s^{(\theta h_{\cdot})} \phi(Y_s)}{1+\epsilon \xi_s^{(\theta h_{\cdot})} \phi(Y_s)} \right)_{s\ge 0}$, we obtain 
\begin{displaymath}
     d\left(\frac{\xi_s^{(\theta h_{\cdot})} \phi(Y_s)}{1+\epsilon \xi_s^{(\theta h_{\cdot})} \phi(Y_s)} \right):=d M^1_s+d A_s,
\end{displaymath}
where 
\begin{align*}
        M_s^1&= \int_0^s \frac{\xi_u^{(\theta h_{\cdot})}}{(1+\epsilon \xi_u^{(\theta h_{\cdot})} \phi(Y_u))^2} \left[ \phi(Y_u) F(u,Y_u) dB_u+\sigma \sqrt{Y_u} \frac{\partial }{\partial y} \phi(Y_u) dB_u+\phi(Y_u) g(u,Y_u) d\beta_u \right]
        \\
        &+\int_0^s \int_0^{\infty} \left[  \frac{\xi_{u-}^{(\theta h_{\cdot})} \phi(Y_{u-}+\sigma_Z z Y_{u-}^{1/\alpha}) e^{\eta(u,Y_{u-},z  \sigma_Z Y_{u-})}}{1+\epsilon \xi_{u-}^{(\theta h_{\cdot})} \phi(Y_{u-}+\sigma_Z z Y_{u-}^{1/\alpha}) e^{\eta(u,Y_{u-},z \sigma_Z Y_{u-})}}-\frac{\xi_{u-}^{(\theta h_{\cdot})} \phi(Y_{u-})}{1+\epsilon \xi_{u-}^{(\theta h_{\cdot})} \phi(Y_{u-})} \right] \tilde{N}(du,dz),
\end{align*}
is a local martingale, and 
\begin{align}\label{integral_term}
   \notag &A_s=\int_0^s \frac{\xi_u^{(\theta h_{\cdot})}}{(1+\epsilon \xi_u^{(\theta h_{\cdot})} \phi(Y_u))^2} \left[ \cA \phi(Y_u)+ \sigma F(u,Y_u) \sqrt{Y_u}  \frac{\partial }{\partial y} \phi(Y_u) \right.
    \\
   \notag  &\quad\left.+\int_0^{\infty} \left( \phi(Y_{u}+\sigma_Z z Y_{u}^{1/\alpha})-\phi(Y_{u})  \right) \left( e^{\eta(u, Y_{u},z \sigma_Z Y_{u}^{1/\alpha})}-1 \right) \nu(dz)\right] du 
    \\
   \notag &- \int_0^s \frac{ \epsilon (\xi_u^{(\theta h_{\cdot})})^2}{(1+\epsilon \xi_u^{(\theta h_{\cdot})} \phi(Y_u))^3} \left[ \left(\phi(Y_u) F(u,Y_u)+\sigma \sqrt{Y_u}\frac{\partial }{\partial y} \phi(Y_u) \right)^2+\phi(Y_u)^2 g(u,Y_u)^2  \right] du 
    \\
   \notag &+\int_0^s \int_0^{\infty} \left[  \frac{\xi_u^{(\theta h_{\cdot})} \phi(Y_{u}+\sigma_Z z Y_{u}^{1/\alpha}) e^{\eta(u,Y_{u},z \sigma_Z Y_u^{1/\alpha})}}{1+\epsilon \xi_u^{(\theta h_{\cdot})} \phi(Y_{u}+\sigma_Z z Y_{u}^{1/\alpha}) e^{\eta(u,Y_{u},z \sigma_Z Y_u^{1/\alpha})}}-\frac{\xi_u^{(\theta h_{\cdot})} \phi(Y_{u})}{1+\epsilon \xi_u^{(\theta h_{\cdot})} \phi(Y_{u})} \right.
    \\
     & \quad\left.- \frac{\xi_u^{(\theta h_{\cdot})}}{(1+\epsilon \xi_u^{(\theta h_{\cdot})} \phi(Y_{u}))^2}  \left( \phi(Y_{u}+\sigma_Z z Y_{u}^{1/\alpha})  e^{\eta(u,Y_{u},z \sigma_z Y_u^{1/\alpha})}- \phi(Y_{u}) \right) \right] \nu(dz) du.
\end{align}
We now check that $M^1$ is actually a square-integrable martingale. In fact, performing a change of variables $\tilde{z}:=z\sigma_Z Y_u^{1/\alpha}$, we have 
\begin{align*}
    \E[[M^1]_s]&\le K_{\epsilon} \E \left[ \int_0^s (\phi(Y_u)+1) du+\int_0^s \int_0^1 \phi(Y_u) \tilde{z}^2 \nu(d\tilde{z}) du+\int_0^s \int_1^{\infty} \phi(Y_u) \nu(d\tilde{z}) \right]  
    \\
    &=K_{\epsilon} \left[ \int_0^s (\E[\phi(Y_u)]+1) du+\int_0^s \E[\phi(Y_u) ] \underbrace{\left(\int_0^{1} \tilde{z}^2 \nu(d\tilde{z}) \right)}_{<\infty} du+\int_0^s \E(\phi(Y_u)) \underbrace{\left(\int_1^{\infty} \nu(d\tilde{z}) \right)}_{<\infty} du \right]  
    \\
   & <\infty.
\end{align*}
for some constant $K_{\varepsilon}$. Consequently, $M^1$ is a square-integrable martingale.

On the other hand, performing a change of variables $\tilde{z}:=z \sigma_Z Y_{u}^{1/\alpha}$ and Taylor's theorem with integral remainder term, we obtain 
\begin{align*}
    \notag &A_s \le \int_0^s \frac{\xi_u^{(\theta h_{\cdot})}}{(1+\epsilon \xi_u^{(\theta h_{\cdot})} \phi(Y_u))^2} \left[ \cA \phi(Y_u)+ \sigma F(u,Y_u) \sqrt{Y_u} \frac{\partial }{\partial y} \phi(Y_u) \right.
    \\
   \notag  &\quad\left.+\sigma_Z^{\alpha} \phi(Y_u) \int_0^{\infty} \left( \phi(Y_{u}+\tilde{z})-\phi(Y_{u})  \right) \left( e^{\eta(u, Y_{u},\tilde{z})}-1 \right) \nu(d\tilde{z})\right] du. 
\end{align*}

Now, let us consider
\begin{align*}
    I&= \int_0^{\infty} \left( \phi(Y_{u}+\tilde{z})-\phi(Y_{u})  \right) \left( e^{\eta(u, Y_{u},\tilde{z})}-1 \right) \nu(d\tilde{z})
    \\
    &\le \int_0^{\infty} \tilde{z}  \left| e^{\eta(u, Y_{s},\tilde{z})}-1 \right| \nu(d\tilde{z}).
\end{align*}
Then, using the explicit form of $h$ as in \eqref{explicit_expression_of_h} and the mean value theorem, we obtain, for some $\tilde{z}_0 \in (0, \tilde{z})$
\begin{align*}
   I &\le \left( \int_0^{1} \tilde{z} \left| -\theta P(t+u) e^{-\theta P(t+u) \tilde{z}_0} \left( \tilde{z}-0 \right) \right| \nu(d\tilde{z})+ \int_1^{\infty} \tilde{z}  \left| e^{\eta(u, Y_{u},\tilde{z})}-1 \right| \nu(d\tilde{z}) \right)
    \\
    &\le \left( \int_0^{1} \tilde{z} \left|\theta P(t) \tilde{z} \right| \nu(d\tilde{z})+2 \int_1^{\infty} \tilde{z} \nu(d \tilde{z})  \right)
    \\
    &\le c_0 \left( \int_0^1 \tilde{z}^2 \nu(d\tilde{z})+ \int_1^{\infty} \tilde{z} \nu(d\tilde{z})\right),
    \end{align*}
    for some constant $c_0$. Hence, 
   \begin{align*}
  A_s &\le \int_0^s \left[ \frac{ab \xi_u^{(\theta h_{\cdot})}}{(1+\epsilon \xi_u^{(\theta h_{\cdot})} \phi(Y_u))^2}+\frac{a \xi_u^{(\theta h_{\cdot})} \phi(Y_u)}{(1+\epsilon \xi_u^{(\theta h_{\cdot})} \phi(Y_u))^2} + \frac{c_1 \xi_u^{(\theta h_{\cdot})} \phi(Y_u)}{(1+\epsilon \xi_u^{(\theta h_{\cdot})}\phi(Y_u))^2}+ c_2 \frac{\xi_u^{(\theta h_{\cdot})} \phi(Y_u)}{(1+\epsilon \xi_u^{(\theta h_{\cdot})} \phi(Y_u))^2} \right] du
  \\
  &\le \int_0^s ab \xi_u^{(\theta h_{\cdot})} du+  c_3\int_0^s \frac{\xi_u^{(\theta h_{\cdot})} \phi(Y_u)}{1+\epsilon \xi_u^{(\theta h_{\cdot})}\phi(Y_u)} du,
\end{align*}
for some constants $c_1,c_2,c_3$. Now, taking expectation, using Fubini's theorem and the fact that a positive local martingale is a supermartingale (see, e.g., \cite{MR2568861}, p.25), we can deduce that 
\begin{align*}
    \E \left[ \frac{\xi_s^{(\theta h_{\cdot})} \phi(Y_s)}{1+\epsilon \xi_s^{(\theta h_{\cdot})} \phi(Y_s)}  \right] &\le \frac{\xi_0^{(\theta h_{\cdot})} \phi(Y_0)}{1+\epsilon \xi_0^{(\theta h_{\cdot})} \phi(Y_0)}+ab \int_0^s \E[\xi_u^{(\theta h_{\cdot})}] du+c_3 \int_0^s \E\left[ \frac{\xi_u^{(\theta h_{\cdot})} \phi(Y_u)}{1+\epsilon \xi_u^{(\theta h_{\cdot})} \phi(Y_u)} \right] du
    \\
    &\le \frac{ \phi(Y_0)}{1+\epsilon \phi(Y_0)}+ab s+ c_3 \int_0^s \E\left[ \frac{\xi_u^{(\theta h_{\cdot})} \phi(Y_u)}{1+\epsilon \xi_u^{(\theta h_{\cdot})} \phi(Y_u)} \right] du.
\end{align*}
Applying Gronwall’s inequality yields
\begin{align*}
     \E \left[ \frac{\xi_s^{(\theta h_{\cdot})} \phi(Y_s)}{1+\epsilon \xi_s^{(\theta h_{\cdot})} \phi(Y_s)}  \right] &\le e^{c_3 s} \left(\frac{\phi(Y_0)}{1+\epsilon \phi(Y_0)}+ab\int_0^s e^{-c_3 u} du \right)
     \\
     &= e^{c_3 s} \left(\frac{\phi(Y_0)}{1+\epsilon \phi(Y_0)}+\frac{ab}{c_3}(1-e^{-c_3 s}) \right).
\end{align*}
This concludes the proof of \eqref{integrability_cond_to_show} and therefore \eqref{integrability_cond}. It remains to verify that $ \E(\xi_{s}^{(\theta h_{\cdot})})=1, \forall s\ge 0$. To do so, we consider 
\begin{displaymath}
       \xi_s^{\epsilon}:= \frac{\xi_s^{(\theta h_{\cdot})}}{1+\epsilon \xi_s^{(\theta h_{\cdot})}}, \; s\in [0,T], \; \xi_0^{(\theta h_{\cdot})}=1, 
   \end{displaymath}
   where $\epsilon>0$ is arbitrary. Applying Itô's formula, we obtain
   \begin{align*}
       d \xi_s^{\epsilon}&= \frac{\xi_s^{(\theta h_{\cdot})}}{(1+\epsilon \xi_s^{(\theta h_{\cdot})})^2} \left( F(s,Y_s) dB_s +g(s,Y_s) d\beta_s \right)
       \\
       &+ \frac{-2\epsilon}{(1+\epsilon \xi_s^{(\theta h_{\cdot})})^3} \frac{(\xi_s^{(\theta h_{\cdot})})^2}{2} \left( (F(s,Y_s))^2 + (g(s,Y_s))^2\right) ds
       \\
       &+\int_0^{\infty} \left( \frac{\xi_{s-}^{(\theta h_{\cdot})}+\xi_{s-}^{(\theta h_{\cdot})}(e^{\eta(s,Y_{s-},z \sigma_Z Y_{s-}^{1/\alpha})}-1)}{1+\epsilon(\xi_{s-}^{(\theta h_{\cdot})}\xi_{s-}^{(\theta h_{\cdot})}(e^{\eta(s,Y_{s-},z \sigma_Z Y_{s-}^{1/\alpha})}-1)}-\frac{\xi_{s-}^{(\theta h_{\cdot})}}{1+\epsilon \xi_{s-}^{(\theta h_{\cdot})}}\right) \tilde{N}(ds,dz)
       \\
       &+\int_0^{\infty} \left[ \frac{\xi_s^{(\theta h_{\cdot})}+ \xi_s^{(\theta h_{\cdot})}(e^{\eta(s,Y_{s},z \sigma_Z Y_{s}^{1/\alpha})}-1)}{1+\epsilon(\xi_s^{(\theta h_{\cdot})}+\xi_s^{(\theta h_{\cdot})}(e^{\eta(s,Y_{s},z \sigma_Z Y_{s}^{1/\alpha})}-1)} -\frac{\xi_s^{(\theta h_{\cdot})}}{1+\epsilon \xi_s^{(\theta h_{\cdot})}}-\frac{\xi_s^{(\theta h_{\cdot})}(e^{\eta(s,Y_{s},z \sigma_Z Y_{s}^{1/\alpha})}-1)}{(1+\epsilon \xi_s^{(\theta h_{\cdot})})^2}\right] \nu(dz) ds
       \\
       &=\frac{\xi_s^{(\theta h_{\cdot})}}{(1+\epsilon \xi_s^{(\theta h_{\cdot})})^2} \left( F(s,Y_s) dB_s +g(s,Y_s) d\beta_s \right)- \frac{\epsilon (\xi_s^{(\theta h_{\cdot})})^2}{(1+\epsilon \xi_s^{(\theta h_{\cdot})})^3} \left( (F(s,Y_s))^2 + (g(s,Y_s))^2\right) ds
       \\
       &+\int_0^{\infty} \left( \frac{\xi_{s-}^{(\theta h_{\cdot})} e^{\eta(s,Y_{s-},z \sigma_Z Y_{s-}^{1/\alpha})}}{1+\epsilon \xi_{s-}^{(\theta h_{\cdot})} (e^{\eta(s,Y_{s-},z \sigma_Z Y_{s-}^{1/\alpha})})}-\frac{\xi_{s-}^{(\theta h_{\cdot})}}{1+\epsilon \xi_{s-}^{(\theta h_{\cdot})}}\right) \tilde{N}(ds,dz)
       \\
       &+\int_0^{\infty} \left( \frac{\xi_s^{(\theta h_{\cdot})} e^{\eta(s,Y_{s},z \sigma_Z Y_{s}^{1/\alpha})} }{1+\epsilon \xi_s^{(\theta h_{\cdot})} e^{\eta(s,Y_{s},z \sigma_Z Y_{s}^{1/\alpha})}}-\frac{\xi_s^{(\theta h_{\cdot})}}{1+\epsilon \xi_s^{(\theta h_{\cdot})}}-\frac{\xi_s^{(\theta h_{\cdot})}(e^{\eta(s,Y_{s},z \sigma_Z Y_{s}^{1/\alpha})}-1)}{(1+\epsilon \xi_s^{(\theta h_{\cdot})})^2} \right) \nu(dz) ds.
    \end{align*}
    Consequently,
    \begin{equation}\label{expression_of_xi_epsilon}
        d\xi_s^{\epsilon}=dM_s^{\epsilon}-A_s^{\epsilon}ds,
    \end{equation}
    where 
    \begin{align*}
        M_s^{\epsilon}&=\int_0^s \frac{\xi_u^{(\theta h_{\cdot})}}{(1+\epsilon \xi_u^{(\theta h_{\cdot})})^2} \left( F(u,Y_u) dB_u +g(u,Y_u) d\beta_u \right)
        \\
        &+ \int_0^s \int_0^{\infty} \left( \frac{\xi_{u-}^{(\theta h_{\cdot})} e^{\eta(u,Y_{u-},z \sigma_Z Y_{u-}^{1/\alpha})}}{1+\epsilon \xi_{u-}^{(\theta h_{\cdot})} e^{\eta(u,Y_{u-},z \sigma_Z Y_{u-}^{1/\alpha})}}-\frac{\xi_{u-}^{(\theta h_{\cdot})}}{1+\epsilon \xi_{u-}^{(\theta h_{\cdot})}}\right) \tilde{N}(du,dz)
    \end{align*}
    is a local martingale part and $(\int_0^s A_u^{\epsilon} du)_{s\ge 0}$ is the bounded variation part, which satisfies 
  \begin{align}\label{bounded_var_term}
    A_s^{\epsilon}&=\epsilon \left[ \frac{ (\xi_s^{(\theta h_{\cdot})})^2}{(1+\epsilon \xi_s^{(\theta h_{\cdot})})^3} \left( (F(s,Y_s))^2 + (g(s,Y_s))^2\right)+ \int_0^{\infty} \frac{(\xi_s^{(\theta h_{\cdot})})^2 (e^{\eta(s,Y_{s},z \sigma_Z Y_{s}^{1/\alpha})}-1)^2}{(1+\epsilon \xi_s^{(\theta h_{\cdot})} e^{\eta(s,Y_{s},z \sigma_Z Y_{s}^{1/\alpha})})(1+\epsilon \xi_s^{(\theta h_{\cdot})})^2} \nu(dz) \right] 
    \end{align}
We now check that $M^{\epsilon}$ is actually a square-integrable martingale. In fact, we have 
\begin{align*}
    \E[[M^{\epsilon}]_s]&= \E \left[ \int_0^s \left( \frac{\xi_u^{(\theta h_{\cdot})}}{(1+\epsilon \xi_u^{(\theta h_{\cdot})})^2} F(u,Y_u)\right)^2 du \right]  + \E \left[ \int_0^s \left( \frac{\xi_u^{(\theta h_{\cdot})}}{(1+\epsilon \xi_u^{(\theta h_{\cdot})})^2} g(u,Y_u)\right)^2 du \right]
      \\
     & +\E \left[\int_0^s \int_0^{\infty} \left( \frac{\xi_u^{(\theta h_{\cdot})} e^{\eta(u,Y_{u},z \sigma_Z Y_{u}^{1/\alpha})}}{1+\epsilon \xi_u^{(\theta h_{\cdot})} e^{\eta(u,Y_{u},z \sigma_Z Y_{u}^{1/\alpha})}}-\frac{\xi_u^{(\theta h_{\cdot})}}{1+\epsilon \xi_u^{(\theta h_{\cdot})}}\right)^2 \nu(dz) du.  \right]  
\end{align*}
Applying a change of variables $\tilde{z}:=z \sigma_Z Y_{u}^{1/\alpha}$, we can see that 
\begin{align*}
    \E[[M^{\epsilon}]_s]&\le \E \left[ \int_0^s \frac{1}{\epsilon^2} k_0 \phi(Y_u) du \right]+  \E \left[ \frac{1}{\epsilon^2} k_1 \phi(Y_u) du \right]
    \\
    &+\E \left[\int_0^s \sigma_Z^{\alpha} \phi(Y_u) \int_0^{\infty} \left( \frac{\xi_u^{(\theta h_{\cdot})} (e^{\eta(u,Y_{u},\tilde{z})}-1)}{(1+\epsilon \xi_u^{(\theta h_{\cdot})} e^{\eta(u,Y_{u},\tilde{z})})(1+\epsilon \xi_u^{(\theta h_{\cdot})})}\right)^2 \nu(d\tilde{z}) du  \right] 
    \\
    &\le C_{\epsilon} \int_0^s  \E(\phi(Y_u)) du+\E \left[\int_0^s \int_0^1 \sigma_Z^{\alpha} \phi(Y_u) \left( \frac{\xi_u^{(\theta h_{\cdot})} (e^{\eta(u,Y_{u},\tilde{z})}-1)}{(1+\epsilon \xi_u^{(\theta h_{\cdot})})}\right)^2 \nu(d\tilde{z}) du \right] 
    \\
    &+ C^{\prime}_{\epsilon} \int_0^s  \E(\phi(Y_u)) \left(\int_1^{\infty} \nu(d\tilde{z}) \right) du 
    \\
    &=C_{\epsilon} \int_0^s  \E(\phi(Y_u)) du+ \E \left[\int_0^s \int_0^1 \left(\frac{(\xi_u^{(\theta h_{\cdot})})^2 \left| -\theta P(t+u) e^{-\theta P(t+u) \tilde{z}_0} \tilde{z} \right|^2}{(1+\epsilon \xi_u^{(\theta h_{\cdot})})^2} \right) \nu(d\tilde{z})  \right]
    \\
    &+ C^{\prime}_{\epsilon} \int_0^s  \E(\phi(Y_u)) \left(\int_1^{\infty} \nu(d\tilde{z}) \right) du,
\end{align*}
for some constants $C_{\epsilon}, C^{\prime}_{\epsilon}$. Here, we used the explicit the expression of $h$ as in \eqref{explicit_expression_of_h}, the mean value theorem, for some $\tilde{z}_0 \in (0, \tilde{z})$. Consequently, using the fact that $\nu$ has finite first moment for the big jumps and finite second moment for the small jumps, $M^{\epsilon}$ is a square integrable martingale.
Moreover, by applying a change of variable $\tilde{z}=z\sigma_Z Y_s^{1/\alpha}$, we can see that the integral term in \eqref{bounded_var_term} can be bounded as follows
    \begin{align*}
        &\int_0^{\infty} \frac{(\xi_s^{(\theta h_{\cdot})})^2 (e^{\eta(s,Y_{s},z \sigma_Z Y_{s}^{1/\alpha})}-1)^2}{(1+\epsilon \xi_s^{(\theta h_{\cdot})} e^{\eta(s,Y_{s},z \sigma_Z Y_{s}^{1/\alpha})})(1+\epsilon \xi_s^{(\theta h_{\cdot})})^2} \nu(dz)
        \\
        &=Y_s \sigma_Z^{\alpha} \int_0^{\infty} \frac{(\xi_s^{(\theta h_{\cdot})})^2 (e^{\eta(s,Y_{s},\tilde{z})}-1)^2}{(1+\epsilon \xi_s^{(\theta h_{\cdot})} e^{\eta(s,Y_{s},\tilde{z})})(1+\epsilon \xi_s^{(\theta h_{\cdot})})^2} \nu(d\tilde{z})
        \\
        &\le \sigma_Z^{\alpha} \phi(Y_s) \frac{(\xi_s^{(\theta h_{\cdot})})^2}{(1+\epsilon \xi_s^{(\theta h_{\cdot})})^2} \int_0^{\infty} (e^{\eta(s,Y_{s},\tilde{z})}-1)^2 \nu(d\tilde{z}),
  \end{align*}
and
  \begin{align*}
      A_s^{\epsilon} &\le \epsilon \xi_s^{(\theta h_{\cdot})} \phi(Y_s) \left[ c_4 \frac{\xi_s^{(\theta h_{\cdot})}}{(1+\epsilon \xi_s^{(\theta h_{\cdot})})^3}+\sigma_Z^{\alpha} \frac{\xi_s^{(\theta h_{\cdot})}}{(1+\epsilon \xi_s^{(\theta h_{\cdot})})^2} \int_0^{\infty} (e^{\eta(s,Y_{s},\tilde{z})}-1)^2 \nu(d\tilde{z})\right]
      \\
      &\le \epsilon \xi_s^{(\theta h_{\cdot})} \phi(Y_s) \left[ c_4 \frac{1}{\epsilon}+\sigma_Z^{\alpha} \frac{1}{\epsilon} \int_0^{\infty} (e^{\eta(s,Y_{s},\tilde{z})}-1)^2 \nu(d\tilde{z})\right]
      \\
      &=\xi_s^{(\theta h_{\cdot})} \phi(Y_s) \left[ c_4 +\sigma_Z^{\alpha} \int_0^{\infty} (e^{\eta(s,Y_{s},\tilde{z})}-1)^2 \nu(d\tilde{z})\right],
  \end{align*}
  for some positive constant $c_4$. Using the explicit expression of $h$ as in \eqref{explicit_expression_of_h} and proceeding as before using the mean value theorem, we obtain
  \begin{align*}
       A_s^{\epsilon} &\le \xi_s^{(\theta h_{\cdot})} \phi(Y_s) \left[ c_4 +\sigma_Z^{\alpha} \left( \int_0^{1} (e^{\eta(s,Y_{s},\tilde{z})}-1)^2 \nu(d\tilde{z})+ \int_{1}^{\infty} (e^{\eta(s,Y_{s},\tilde{z})}-1)^2 \nu(d\tilde{z})\right)\right]
       \\
       &\le \xi_s^{(\theta h_{\cdot})} \phi(Y_s) \left[ c_4 +c_5\int_0^1 \tilde{z}^2 \nu(d\tilde{z})+4 \int_1^{\infty} \nu(d\tilde{z})\right]
       \\
       &\le c_6 \xi_s^{(\theta h_{\cdot})} \phi(Y_s),
  \end{align*}
  for some positive constants $c_5$ and $c_6$. In addition, we can deduce by Fubini’s theorem that 
  \begin{displaymath}
      \E \left[ \int_0^s A_u^{\epsilon} du  \right] \le c_6 \E \int_0^s  \xi_u^{(\theta h_{\cdot})} \phi(Y_u) du= c_6  \int_0^s  \E \left( \xi_u^{(\theta h_{\cdot})} \phi(Y_u) \right) du <\infty.
 \end{displaymath}
 Taking the expectation in \eqref{expression_of_xi_epsilon} and using \eqref{expression_of_xi_epsilon}, we can see that 
 \begin{align*}
     \E\left[ \xi_s^{\epsilon}  \right]&= \xi_0^{\epsilon}-\E \int_0^s A_u^{\epsilon} du=\frac{1}{1+\epsilon} -\E \int_0^s A_u^{\epsilon} du.
 \end{align*}
 Note that $A_s^{\epsilon} \longrightarrow 0$ as $\epsilon \downarrow 0$. Therefore, letting $\epsilon \downarrow 0$ and using the dominated convergence theorem, we obtain $\E(\xi_s^{(\theta h_{\cdot})})=1$, for each $s \in [0,T]$. This completes the proof. \qedhere
 \end{proof}

 \section{Conclusion}
 Our work is inspired by Hata and Sekine’s work \cite{hata2017risk}. In contrast to their framework, we consider an economic factor process driven by a spectrally positive $\alpha$-stable Lévy process $Z$ with Lévy measure $ \nu(dz)=C_{\alpha} z^{-(1+\alpha)} \1_{\{z>0\}} dz, \; \alpha \in (1,2)$, instead of a compound Poisson process. By applying an appropriate change of measure technique, we reduce the original risk-sensitive stochastic control problem to an equivalent classical stochastic control problem. This transformation enables us to derive the associated Hamilton-Jacobi-Bellman (HJB) equation. We show that this HJB equation admits a unique smooth $C^{1,2}$ solution. Furthermore, via a verification theorem, we prove that this solution, together with the candidate optimal control, indeed solves the original risk-sensitive stochastic control problem.

 \section*{Acknowledgment}
 We would like to thank the University of Mayotte for inviting us to present this project and for the insightful discussions that followed. Peng Jin was supported by the Guangdong Provincial Key Laboratory of
IRADS (2022B1212010006, open project code: UICR0600008-2).

\bibliographystyle{amsplain}
\phantomsection\addcontentsline{toc}{section}{\refname}\bibliography{Bibliography}
\end{document}